\documentclass[11pt,leqno]{amsart}
\usepackage{tgtermes}

\makeatletter
\newcommand{\sectionnotoc}[1]{%
  \begingroup
  \let\@tocwrite\@gobbletwo
  \section*{#1}
  \endgroup
}
\makeatother

\usepackage[T1]{fontenc}
\usepackage[utf8]{inputenc} % solo pdfLaTeX
\usepackage{csquotes}
\usepackage{physics}
\usepackage{mathtools}
\usepackage{amssymb}
\usepackage{amsthm}
\usepackage{xcolor}
\usepackage[colorlinks=true, pdfstartview=FitV, linkcolor=blue, citecolor=blue, urlcolor=blue]{hyperref}
\usepackage{mathrsfs}
\usepackage[a4paper,left=2.5cm,right=2.5cm]{geometry}
\usepackage{tikz-cd}

\newcommand{\R}{\mathbb{R}}
\newcommand{\C}{\mathbb{C}}

\def\cH{\mathcal{H}}

\def\cW{\mathcal{W}}

\theoremstyle{plain}
\newtheorem{theorem}{Theorem}[section]     %definizione ambiente teorema
\newtheorem{proposition}[theorem]{Proposition}    %definizione ambiente proposizione
\newtheorem{lemma}[theorem]{Lemma}            %definizione ambiente lemma
\theoremstyle{definition}
\newtheorem{remark}[theorem]{Remark} 
 
\numberwithin{equation}{section}

\begin{document} 
\title[]{Self-adjoint extensions of Maxwell operators on spaces with conical singularities}%%%%%%%%%%%%
\author{Davide Tramontana}

\thanks{The author is a member of the Research Group GNAMPA of INdAM}

\begin{abstract}
We study self-adjoint extensions of Maxwell operators on metric cones in dimensions two and three to determine when a boundary
condition at the vertex is needed for the associated Cauchy problem to be well posed.
In dimension two, no such condition is required,
regardless of the cone angle. In dimension three, the answer depends on the topology of the surface forming the link of the cone.
If the space of harmonic $1$-forms on the link is trivial, the Cauchy problem is well posed without a boundary condition at the vertex. Otherwise, we characterize all self-adjoint extensions by explicit conditions relating the incoming and outgoing harmonic components of the electromagnetic field at the vertex. Each such condition yields a well-posed Cauchy problem and ensures conservation of energy.
\end{abstract}

\maketitle
\tableofcontents          

\section{Introduction}
This work concerns the well-posedness of Maxwell's equations on spaces with conical singularities and the role of the cone tip in
determining the evolution. Our approach is based on the study of self-adjoint extensions of the Maxwell operator, initially defined on compactly supported smooth forms on the regular part of the space, with the domain of each extension encoding the admissible behavior of the electromagnetic field near the vertex. We determine when the operator is essentially self-adjoint, so that no additional conditions at the tip are needed, and when different self-adjoint extensions give rise to distinct
unitary evolutions.

This work is divided into two main parts. In the first part, we study Maxwell's equations on a two-dimensional metric cone
$\mathrm{C}(\mathbb{S}^1_{\alpha})$, with $\alpha>0$. This $2d$  setting is motivated by the planar reduction of Maxwell's equations in which the electric field lies in the $(x,y)$-plane, the magnetic field is directed along the $z$-axis, and both fields are independent of $z$. We prove that
the corresponding Maxwell operator is essentially self-adjoint
for every $\alpha>0$, thereby obtaining a well-posed evolution
without imposing additional boundary conditions at the cone tip (see Subsection \ref{subsec.max2d}). In the second part, we consider three-dimensional metric cones
$\mathrm{C}(N)$, where $N$ is a closed, connected, oriented Riemannian manifold.
In this case, essential self-adjointness depends on the topology
of $N$. More precisely, the three-dimensional Maxwell operator is
essentially self-adjoint if and only if
$\mathscr{H}^1(N;\C)=\{0\}$. When
$m=\dim_\C\mathscr{H}^1(N;\C)>0$, we classify all its self-adjoint
extensions and characterize their domains through explicit
conditions on the traces of the harmonic components of the electric
and magnetic fields at the cone tip. We refer to Subsection \ref{subsec.max3d} for more details of this part and the statement of the main results.

In dimension two, our well-posedness analysis relies on the geometry of $\mathbb{S}^1_\alpha$, which provides a global Fourier decomposition of the electric and magnetic fields. This decomposition, together with the asymptotic behavior of modified Bessel functions, allows us to establish essential self-adjointness of the Maxwell operator. In dimension three, the corresponding global decomposition is obtained through the Hodge decomposition theorem on $N$. Combined with a similar analysis of modified Bessel functions, it yields essential self-adjointness and hence well-posedness when $\mathscr{H}^1(N;\C)=\{0\}$. On the other hand, when this space is nontrivial, the harmonic components require a separate analysis: the evolution depends on the choice of a self-adjoint extension, each of which determines a well-posed problem with specific conditions at the cone tip (see Subsection \ref{subsec.conetip} for an extensive discussion). Our analysis is thus related to the study of
self-adjoint realizations of differential operators in singular settings (cf. \cite{GM,CdV}), namely spaces with conical singularities.

The study of spectral geometry on spaces with conical singularities \cite{C1,C2,C3,C4} provides a natural setting for the analysis of wave propagation and diffraction. The diffraction results on metric cones \cite{CT,CT2} were extended to propagation results on general conic manifolds in \cite{MW}, with further developments concerning geometric diffraction \cite{FHH} and diffractive contributions to the wave trace \cite{FW,Wu}. Related questions in scattering theory have also been investigated
on asymptotically conic manifolds using tools from Cheeger's spectral geometry and Hodge theory, including the study of the scattering matrix for the $p$-form Laplacian \cite{CW}.

Our analysis uses the formulation of Maxwell's equations in terms of differential forms. In dimension three, the Hodge decomposition on $N$ induces an orthogonal decomposition of the fields on the cone and allows us to isolate the harmonic modes responsible for the failure of essential self-adjointness. The resulting self-adjoint extensions are parametrized by the unitary group $U(m)$. Each extension yields a well-posed evolution that preserves the $L^2$ norm and propagates the divergence-free constraints. Moreover, the conditions at the vertex admit an interpretation as unitary relations between incoming and outgoing harmonic amplitudes (see Section \ref{sec.fincomm}).

We begin by recalling the differential-form formulation of Maxwell's
equations.
\subsection{Maxwell's equations in the Euclidean setting}\label{sub.MaxR4}
Maxwell's equations on $\mathbb{R}^4$ in vacuum are formulated as 
\begin{equation}\label{eq.MaxwellR4}
\begin{cases}
\partial_t E -\mathrm{curl} \,B=0 \\
\partial_t B+\mathrm{curl} \, E=0 \\
\mathrm{div}\, E=0 \\
\mathrm{div}\, B=0.
\end{cases}
\end{equation}
It is well known that (cf., e.g., Section 1.5 in \cite{BM}) by considering $\mathbb{R}^4=\mathbb{R}_t\times \mathbb{R}_x^3$ 
endowed with the Minkowski metric 
$g_{\mathcal{M}}=-dt^2+dx^2+dy^2+dz^2$ and on denoting by
$d_{\mathcal{M}}$ and by $\ast_{\mathcal{M}}$ the exterior derivative and the $\ast$-Hodge operator
on the Minkowski spacetime $(\mathbb{R}^4,g_{\mathcal{M}})$, we may reduce
\eqref{eq.MaxwellR4} to find a solution of 
\begin{equation}\label{eq.MaxwelldastdastR4}
\begin{cases}
d_{\mathcal{M}} \omega=0\\
\ast_{\mathcal{M}} d_{\mathcal{M}} \ast_{\mathcal{M}}\omega=0,
\end{cases}
\end{equation}
where $\omega$ is a $2$-form written as $\omega=E\wedge dt+B$ (i.e. $E$ is a $1$-form and $B$ is a $2$-form), that is equivalent to solving 
\begin{equation}
\begin{cases}\label{eq.MaxwelldastdastR4bis}
&\partial_t E  -d^\ast B=0 \\
&\partial_t B+dE=0 \\
&d^\ast E=0 \\
&d B=0,
\end{cases}
\end{equation}
where here $d$ and $d^\ast$ are the exterior derivative and its formal adjoint on $(\mathbb{R}^3,g_E)$. 

This new (more geometric) formulation allows us to extend the study of Maxwell's equations in different non-Euclidean geometric contexts. In particular in this work, we use such a new formulation to study Maxwell's equations on spaces with conical singularities.  
\subsection{Spaces with conical singularities}\label{sub.conelike}
The notion of a space with conical singularities was introduced by Cheeger in \cite{C1}. In this work, we focus on (completed) metric cones, which provide a basic example of spaces with a single conical singularity and are defined as follows.

Let $N$ be a smooth closed manifold.
\textit{A metric cone $\mathrm{C}(N)$ on $N$}
is defined as a Riemannian manifold $((0,+\infty)_r\times N,g)$
where   
\[
g=dr^2+r^2h,
\]
and $h$ is a Riemannian metric on $N$.
Then, from $\mathrm{C}(N)$ we get a space with conical singularities, sometimes called completed metric cone, of the form
\[
\mathrm{C}^\ast(N)=\lbrace p \rbrace \cup \mathrm{C}(N),
\]  
where $\lbrace p \rbrace $ represents the vertex of the cone, where all the points $(0,y)$ with $y \in N$ are identified. 
Throughout this work, differential forms and differential operators on
the completed metric cone $\mathrm{C}^\ast(N)$ are understood to be defined on its regular
part $\mathrm{C}(N)$ (cf. \cite{C1}). The behavior at the cone tip is encoded in the domains of
the corresponding closed operators in $L^2$. Thus, in this work, as specified below, the evolution
equations are formulated on $\mathbb R \times \mathrm{C}(N)$, while their
self-adjoint realizations determine the dynamics on the singular space
$\mathrm{C}^\ast(N)$ (see Section \ref{sec.fincomm} for a more detailed discussion).

\subsection{Maxwell's equations on 2d cones}\label{subsec.max2d}
As anticipated above, our study of Maxwell's equations on a bidimensional cone is motivated by the case in which the electric field lies
in the $(x,y)$-plane and the magnetic field along the $z$-axis in $\mathbb{R}^3$, namely $E,B \in \mathscr{D}'(\mathbb{R}^4;\C^3)$ 
are of the form
$E=(E_1,E_2,0)$ and $B=(0,0,B_3)$,
with $E_1,E_2,B_3 \in \mathscr{D}'(\mathbb{R}^4;\C)$, and solve
\begin{equation}\label{eq.MaxwellR12}
\begin{cases}
\partial_t E_1 -\partial_y B_3=0 \\
\partial_t E_2+\partial_xB_3=0\\
0= \partial_z E_1\\
0=\partial_z E_2\\
\partial_t B_3-\partial_yE_1+\partial_xE_2=0\\
\partial_x E_1+\partial_y E_2=0, \ \ \partial_zB_3=0 \\
E_1(0,\cdot)=E_{0,1} \\
E_2(0,\cdot)=E_{0,2} \\
B_3(0,\cdot)=B_{0,3} 
\end{cases}
\end{equation}
with $E_{0,1},E_{0,2},B_{0,3} \in \mathscr{D}'(\mathbb{R}^3;\C)$.
We then use the geometric formulation presented in Subsection \ref{sub.MaxR4} to study this problem in a space with conical singularities. First, notice that in this $2d$ framework, writing $E=E_1dx+E_2dy$ and $B=B_3dx\wedge dy$ 
we have that \eqref{eq.MaxwellR12} can be rewritten with the language of $k$-forms as
\begin{equation}\label{eq.MaxwellR12ddelta}
\begin{cases}
\partial_t E -d^\ast B=0 \\
\partial_t B+d E=0 \\
 d^\ast E=0\\
E_1(0,\cdot)=E_{0,1} \\
E_2(0,\cdot)=E_{0,2} \\
B_3(0,\cdot)=B_{0,3},
\end{cases}
\end{equation}
where $E_1=E_1(t,x,y)$, $E_2=E_2(t,x,y)$ and $B_3=B_3(t,x,y)$.
Indeed, 
\[
-d^\ast B=\ast d B_3=\ast (\partial_x B_3dx+\partial_yB_3dy)=\partial_xB_3dy-\partial_yB_3dx,
\]
and
\[
dE=(\partial_xE_2-\partial_yE_1)dx\wedge dy, \quad d^\ast E=-(\partial_x E_1+\partial_yE_2),
\]
while the fact that $E,B$ are independent of $z$ follows from the fact that in \eqref{eq.MaxwellR12} we require $\partial_z E_1=0$, $\partial_zE_2=0$ and $\partial_z B_3=0$.

In the spirit of this formulation,
since the exterior derivative $d$ and the
operator $d^\ast$ make sense on every smooth Riemannian manifold, 
we give a precise
formulation 
of the problem \eqref{eq.MaxwellR12ddelta}
on a bidimensional metric
cone as follows.

For $\alpha>0$ we consider the metric cone 
$\mathrm{C}(\mathbb{S}_\alpha^1)$ as the smooth manifold $(0,+\infty)_r \times (\R/\alpha\mathbb{Z})_\theta$, endowed with the metric $g=dr^2+r^2d\theta^2$. Furthermore we consider the Hilbert space  
\[
\cH_2:=L^2(\mathrm{C}(\mathbb{S}^1_\alpha);\Lambda^1T^\ast \mathrm{C}(\mathbb{S}^1_\alpha)_\C) \oplus L^2(\mathrm{C}(\mathbb{S}^1_\alpha); \Lambda^2T^\ast \mathrm{C}(\mathbb{S}^1_\alpha)_\C),
\] 
endowed with the inner product 
\[
\langle v,v' \rangle_{\cH_2}:=\langle v_1,v_1'\rangle_{L^2}+\langle v_2,v_2'\rangle_{L^2}, \quad v=(v_1,v_2) , \ v'=(v_1',v_2') \in \cH_2.
\]
In this framework, on denoting with $d$ and $d^\ast$ the exterior derivative and its formal adjoint on $\mathrm{C}(\mathbb{S}_\alpha^1)$, respectively, we study the problem
\begin{equation}\label{mainprob2maintheo}
\begin{cases}
\partial_t 
\begin{pmatrix}
    E \\
    B
\end{pmatrix}+
\begin{pmatrix}
0 & -d^\ast \\
d & 0
\end{pmatrix}
\begin{pmatrix}
    E \\
    B
\end{pmatrix}
=0 \quad \text{in} \  \ \R\times \mathrm{C}(\mathbb{S}^1_\alpha), 

\vspace{2mm}

\\

\begin{pmatrix}
    E(0,\cdot)\\
    B(0,\cdot)
\end{pmatrix}=
\begin{pmatrix}
E_0 \\
B_0 
\end{pmatrix}\in D_2,
\end{cases}
\end{equation}
where 
\[
D_2:=\bigl\lbrace (v_1,v_2) \in \cH_2; \; dv_1 \in L^2(\mathrm{C}(\mathbb{S}^1_\alpha);\Lambda^2T^\ast \mathrm{C}(\mathbb{S}^1_\alpha)_\C), \,  d^\ast v_2 \in L^2(\mathrm{C}(\mathbb{S}^1_\alpha);\Lambda^1T^\ast \mathrm{C}(\mathbb{S}^1_\alpha)_\C) \bigr\rbrace \subseteq \cH_2,
\]
that, if we want to include the divergence condition read as 
\begin{equation}\label{mainprob2maintheodivcond}
\begin{cases}
\partial_t 
\begin{pmatrix}
    E \\
    B
\end{pmatrix}+
\begin{pmatrix}
0 & -d^\ast \\
d & 0
\end{pmatrix}
\begin{pmatrix}
    E \\
    B
\end{pmatrix}
=0 \quad \text{in} \  \ \R\times \mathrm{C}(\mathbb{S}^1_\alpha) 

\vspace{2mm}

\\
d^\ast E=0 \quad \text{in} \  \ \R\times \mathrm{C}(\mathbb{S}^1_\alpha)

\vspace{2mm}

\\

\begin{pmatrix}
    E(0,\cdot)\\
    B(0,\cdot)
\end{pmatrix}=
\begin{pmatrix}
E_0 \\
B_0 
\end{pmatrix}\in D_2,
\end{cases}
\end{equation}
and we prove the following well-posedness result. 
\begin{theorem}\label{theo.WP2}
There exists a unique solution 
\[
(E,B) \in C(\R;D_2)\cap C^1(\R; \cH_2)
\]
of the problem \eqref{mainprob2maintheo} and if $(E,B)$ and $(E', B')$ are solutions of \eqref{mainprob2maintheo} with respective initial data $(E_0,B_0)$ and $(E_0',B_0')$, for all $t\in \R$, we have 
\begin{equation}\label{eq.stability2}
\|E(t)-E'(t)\|^2_{L^2}+\|B(t)-B'(t)\|^2_{L^2}=\|E_0-E_0'\|^2_{L^2}+\|B_0-B_0'\|^2_{L^2}.
\end{equation}
Moreover, if $E_0$ satisfies the divergence-free condition $d^\ast E_0=0$ we have that $d^\ast E=0$, and then the pair $(E,B)$ solves also \eqref{mainprob2maintheodivcond}.
\end{theorem}
To obtain this well-posedness result in Subsection \ref{subsec.maintheo2} we study the self-adjointness properties of the operator  
\begin{equation}\label{eq.defA2maintheo}
A_2=i
\begin{pmatrix}
0 & -d^\ast \\
d & 0
\end{pmatrix},
\end{equation}
initially defined on smooth and compactly supported forms.

\subsection{Maxwell's equations on 3d cones}\label{subsec.max3d}
We now focus on the $3d$-case. In this framework we work on a metric cone $\mathrm{C}(N)$ constructed over a closed connected oriented manifold $N$ with $\mathrm{dim} \, N=2$.

Hence, in this context, the Cauchy problem for the Maxwell's equations (without considering the divergence condition) on $\mathrm{C}(N)$ is given by 
\begin{equation}\label{eq.Maxwell3}
\begin{cases}
\partial_t E-d^\ast B=0 \quad \text{in} \ \ \R \times \mathrm{C}(N)\\
\partial_t B+dE=0 \quad \text{in} \ \ \R \times \mathrm{C}(N)\\
E(0,\cdot)=E_0, \quad B(0,\cdot)=B_0 \quad \text{in} \ \ \mathrm{C}(N),
\end{cases}
\end{equation}
where here $d$ and $d^\ast$ denote the exterior derivative and its formal adjoint on $\mathrm{C}(N)$, respectively.

Now, if $B\in\Omega_c^2(\mathrm{C}(N);\C)$, through the $\ast$-Hodge operator on $\mathrm{C}(N)$, we can identify it with a 1-form $\widetilde{B}=\ast B$. Hence, if we define the operator
\[
\mathsf{C}=\ast d:\Omega^1_c(\mathrm{C}(N);\C)\to\Omega^1_c(\mathrm{C}(N);\C),
\]
and introduce the Hilbert space
\[
\cH_3:=L^2(\mathrm{C}(N);\Lambda^1T^\ast \mathrm{C}(N)_\C)\oplus L^2(\mathrm{C}(N);\Lambda^1T^\ast \mathrm{C}(N)_\C),
\]
endowed with the inner product 
\[
\langle v,v' \rangle_{\cH_3}:=\langle v_1,v_1'\rangle_{L^2}+\langle v_2,v_2'\rangle_{L^2}, \quad v=(v_1,v_2) , \ v'=(v_1',v_2') \in \cH_3,
\]
by identifying $B$ with $\widetilde{B}$, we may rewrite \eqref{eq.Maxwell3} as
\begin{equation}\label{eq.MaxwellCmaintheo}
\begin{cases}
\partial_t
\begin{pmatrix}
E\\
B
\end{pmatrix}
+
\begin{pmatrix}
0&-\mathsf{C}\\
\mathsf{C}&0
\end{pmatrix}
\begin{pmatrix}
E\\
B
\end{pmatrix}
=0 \quad \text{in} \ \ \R \times \mathrm{C}(N),
\vspace{1mm}
\\
\begin{pmatrix}
E(0,\cdot)\\
B(0,\cdot)
\end{pmatrix}
=
\begin{pmatrix}
E_0\\
B_0
\end{pmatrix} \in D_3,
\end{cases}
\end{equation}
where here
\[
D_3:=\lbrace (v_1,v_2) \in \cH_3; \; \mathsf{C} v_1 , \mathsf{C} v_2 \in L^2(\mathrm{C}(N);\Lambda^1T^\ast \mathrm{C}(N)_\C) \rbrace \subseteq \cH_3.
\] 
Moreover, since $dB=0$ if and only if $d^\ast \widetilde{B}=0$, we get that, in this case the problem involving the divergence-free condition reads as 
\begin{equation}\label{eq.MaxwellCmaintheodivcond}
\begin{cases}
\partial_t
\begin{pmatrix}
E\\
B
\end{pmatrix}
+
\begin{pmatrix}
0&-\mathsf{C}\\
\mathsf{C}&0
\end{pmatrix}
\begin{pmatrix}
E\\
B
\end{pmatrix}
=0 \quad \text{in} \ \ \R \times \mathrm{C}(N),
\vspace{2mm}
\\
d^\ast E=0, \ \ d^\ast B=0 \quad \text{in} \ \ \R \times \mathrm{C}(N),
\vspace{2mm}
\\
\begin{pmatrix}
E(0,\cdot)\\
B(0,\cdot)
\end{pmatrix}
=
\begin{pmatrix}
E_0\\
B_0
\end{pmatrix} \in D_3.
\end{cases}
\end{equation}
As anticipated before, to establish well-posedness for this Cauchy problem, we have to distinguish between the cases $\mathscr{H}^1(N;\C)=\{0\}$ and $\mathscr{H}^1(N;\C)\neq\{0\}$. By the Hodge decomposition theorem (see Theorem \ref{theo.Hodge}), this distinction determines whether a nontrivial harmonic component appears in the decomposition of $L^2$ forms on $\mathrm{C}(N)$.

Similarly to the two-dimensional case, our analysis in this framework relies on the self-adjoint extensions of the operator
\begin{equation}\label{eq.defA3maintheo}
A_3=i
\begin{pmatrix}
0&-\mathsf{C}\\
\mathsf{C}&0
\end{pmatrix},
\end{equation}
defined on smooth and compactly supported forms. 

We first consider the case $\mathscr{H}^1(N;\C)=\{0\}$. Among closed, connected, orientable surfaces, this condition is equivalent to $N$ being diffeomorphic to $\mathbb{S}^2$ and imposes no restriction on the choice of the smooth Riemannian metric $h$. Under this assumption, the following theorem establishes well-posedness for Maxwell's equations on three-dimensional cones.
\begin{theorem}\label{theo.WP3}
Let $N$ be a closed connected oriented manifold with $\mathrm{dim} \,N=2$ and $\mathscr{H}^1(N;\C)=\{0\}$. 
Then, there exists a unique solution
\[
(E,B) \in C(\R;D_3)\cap C^1(\R; \cH_3)
\]
of the problem \eqref{eq.MaxwellCmaintheo} and if $(E,B)$ and $(E', B')$ are solutions of \eqref{eq.MaxwellCmaintheo} with respective initial data $(E_0,B_0)$ and $(E_0',B_0')$, for all $t\in \R$, we have 
\begin{equation}\label{eq.stability3}
\|E(t)-E'(t)\|^2_{L^2}+\|B(t)-B'(t)\|^2_{L^2}=\|E_0-E_0'\|^2_{L^2}+\|B_0-B_0'\|^2_{L^2}.
\end{equation}
Furthermore, if $E_0$ and $B_0$ satisfy the divergence-free conditions $d^\ast E_0=0$ and $d^\ast B_0=0$, we have that $d^\ast E=0$ and $d^\ast B=0$ and then the pair $(E,B)$ solves \eqref{eq.MaxwellCmaintheodivcond}.
\end{theorem}

We now focus on the general case, where $\mathrm{dim}_\C\, \mathscr{H}^1(N;\C)=m \geq 0$. As anticipated before our analysis consists in a deep study of the spectral properties of (the restrictions of) the operator 
\[
A_3=i
\begin{pmatrix}
0&-\mathsf{C}\\
\mathsf{C}&0
\end{pmatrix}.
\]
More precisely, we study the self-adjoint extensions of the closure of the symmetric operator 
\[
A_3^0:D_3^0 \subseteq \cH^3 \rightarrow \cH^3,
\]
defined on compactly supported smooth forms
\[
D_3^0= \Omega^1_c(\mathrm{C}(N);\C)\times \Omega^1_c(\mathrm{C}(N);\C),
\]
by 
\[
v=\begin{pmatrix}E\\B\end{pmatrix}
\mapsto A^0_3v=i
\begin{pmatrix}
0&-\mathsf{C}\\
\mathsf{C}&0
\end{pmatrix}
\begin{pmatrix}
E\\
B
\end{pmatrix}, \quad v \in D_0^3.
\]
This operator is closable and its closure is denoted by 
\begin{equation}\label{eq.defA3min}
A_{3,\min}:D(A_{3,\min})\subseteq \cH_3\rightarrow \cH_3,
\end{equation}
where 
\[
D(A_{3,\min})=D(\overline{A_3^0})=\overline{D_0^3}^{\|\cdot\|_{A_3}},
\]
with $\|\cdot\|_{A_3}$ the graph norm, defined by 
\begin{equation}\label{eq.defgraphnorm}
\|v\|_{A_3^0}=\sqrt{\|v\|^2_{\cH_3}+\|A_3v\|^2_{\cH_3}}, \quad v \in D_3^0.
\end{equation}
In the following we will relate this operator with the operator $(A_{3,\max},D_{\max}(A_3))$ defined as the restriction of $A_3$ on the set 
\[
D_{\max}(A_3)=\lbrace v \in \cH^3; A_3 v \in \cH^3 \rbrace, 
\]
namely 
\[
D_{\max}(A_3)=D_3.
\]
Under this notation we have the next result which extends Theorem \ref{theo.WP3}.

\begin{theorem}\label{theo.nonsa}
Let $m=\mathrm{dim}_\C(\mathscr{H}^1(N;\C))$. Then, the operator $(A_{3,\min},D(A_{3,\min}))$ is self-adjoint if and only if $m=0$.
\end{theorem}
Finally, if $m>0$, there exists a bijection between the self-adjoint extensions of $(A_{3,\min},D(A_{3,\min}))$ and $U(m)$, the group of unitary transformations of $\C^m$. These extensions can be characterized in terms of boundary conditions at the vertex of the cone $\mathrm{C}(N)$. More precisely, let $J$ denote the complex matrix representing the action of $\ast_N$ on harmonic forms (see \eqref{eq.defJ}), and let $\tau_E$ and $\tau_B$ denote the traces at the cone tip of the (harmonic part of) the electric and magnetic vector fields, respectively (see \eqref{eq.deftau}). We then have the following result.

\begin{theorem}\label{theo.charsa}
Let $A_{3,\min}:D(A_{3,\min})\subseteq \cH_3\rightarrow \cH_3$, be the symmetric closed operator defined in \eqref{eq.defA3min} and let $m=\mathrm{dim}_\C\mathscr{H}^1(N;\C)>0$. Then, there exists a bijection between the self-adjoint extensions of $(A_{3,\min},D(A_{3,\min}))$ and $U(m)$, and, for each $S \in U(m)$, the corresponding self-adjoint extension $(A_3^S,D(A_3^S))$ is defined by the restriction of $A_3$ to the set 
\begin{equation}\label{eq.domains}
D_3^S=\lbrace v=(E,B) \in D_3; \; \tau_E-J \tau_B=S (\tau_E+J\tau_B) \rbrace.  
\end{equation}
In particular if $(E_0,B_0) \in D_3^S$ there exists a unique solution
\[
(E,B) \in C(\R;D_3^S)\cap C^1(\R; \cH_3)
\]
of the problem \eqref{eq.MaxwellCmaintheo} and if $(E,B),(E', B')  \in C(\R;D_3^S)\cap C^1(\R; \cH_3)$ are solutions of \eqref{eq.MaxwellCmaintheo} with respective initial data $(E_0,B_0),(E_0',B_0') \in D_3^S$, for all $t\in \R$, we have 
\begin{equation*}
\|E(t)-E'(t)\|^2_{L^2}+\|B(t)-B'(t)\|^2_{L^2}=\|E_0-E_0'\|^2_{L^2}+\|B_0-B_0'\|^2_{L^2}.
\end{equation*}
Finally, if $E_0$ and $B_0$ satisfy the divergence-free conditions $d^\ast E_0=0$ and $d^\ast B_0=0$, we have that $d^\ast E=0$ and $d^\ast B=0$ and then the pair $(E,B)$ solves \eqref{eq.MaxwellCmaintheodivcond}.
\end{theorem}

\subsection{Outline} The next sections are organized as follows. In Section \ref{sec.pre}, we fix the notation and recall the preliminary notions and some results needed throughout the paper. Section \ref{sec.proofs} contains the proofs of the main theorems. In Section \ref{sec.fincomm}, we discuss the physical interpretation of our results and their relation to results for the scalar wave equation. Finally, Appendix \ref{sec.app} collects some standard theorems used in the paper.

\section{Preliminaries}\label{sec.pre}
 
\subsection{Basics of Differential Forms}\label{sub.difform}
In this subsection we fix our notation to deal with $k$-forms on a smooth oriented Riemannian manifold $(M,g)$, which in the following will be the metric cone under consideration in the $2d$ and $3d$ setting. We refer the reader to \cite{We,De} for further details. 

Let $(M,g)$ be a smooth Riemannian manifold with $\mathrm{dim} \, M=n$, and denote by $T^\ast M_\C=T^\ast M \otimes_\R \C$ the complexified cotangent bundle.

The space of $k$-forms,
denoted by $\Omega^k(M;\C)$, is the space
$C^\infty(M;\Lambda^kT^\ast M_\C)$ endowed with 
the Fréchet topology induced by the seminorms 
\[
p_K^\ell(\varphi):=\max_{\abs{I}=k, \ \abs{\alpha} \leq \ell}\sup_{x \in K}\abs{\partial^\alpha \varphi_I(x)}, \quad \varphi \in C^\infty(M,\Lambda^k T^\ast M_\C),  
\]
where $\ell \in \mathbb{N}_0$, $U\subseteq M$ is a local open set, $K\subseteq U$
is a compact subset, and $\varphi=\sum_{I \in I(n,k)} \varphi_I(x)dx_I$, where $dx_I:=dx_{i_1} \wedge dx_{i_2} \dots \wedge dx_{i_k}$, if $I=(i_1,\dots,i_k) \in I(n,k)=\lbrace I=(i_1,i_2,\dots,i_k); 1 \leq i_1< i_2 < \dots <i_k\leq n \rbrace$. 
We also denote by $\Omega_c^k(K;\C)$ the set of the $k$-forms with support contained in $K\subseteq M$ compact, endowed
with the induced topology, and by $\Omega_c^k(M;\C)=\cup_K \Omega_c^k(K;\C)$ the space of forms with compact support, endowed with the topology induced by the inductive limit.

In the following we denote by $d$ the exterior derivative on $M$, by $\ast:\Omega^k(M;\C) \rightarrow \Omega^{n-k}(M;\C)$ the $\ast$-Hodge operator on $(M,g)$, which  satisfies $\ast^2=(-1)^{nk+k}$ when acting on $k$-forms, and finally by  $d^\ast$ the formal adjoint of $d$, which in turn satisfies $d^\ast=(-1)^{n(k+1)+1} \ast d \ast$ when acting on $k$-forms.

Let us recall also the construction of the Hilbert space $L^2$ made of $k$-forms. If $\varphi, \psi \in \Omega^k_c(M;\C)$ we may define the $L^2$-product between them 
and the induced $L^2$-norm, respectively by  
\[
\langle \varphi, \psi \rangle_{L^2}:= \int_M \varphi \wedge \ast\overline{\psi}, \quad \|\varphi \|_{L^2}:= \langle \varphi, \varphi \rangle_{L^2}^{1/2}. 
\]
We define the \textit{$L^2$-space of $k$-forms}, as the completion of the space $\Omega^k_c(M;\C)$
with respect to this $L^2$-norm, that is 
\[
L^2(M;\Lambda^kT^\ast M_\C):=\overline{\Omega^k_c(M;\C)}^{\|\cdot \|_{L^2}}.
\] 

It is also useful to recall the notion of a $k$-current (see \cite{De}),
which extends the notion of a scalar distribution to differential forms.
Just as distributions provide a natural framework for weak derivatives
of scalar functions, currents allow us to interpret differential
operators acting on $L^2$ $k$-forms in a distributional sense.

The space of the \textit{$k$-currents} on $M$, 
denoted by $\mathscr{D}'_k(M;\C)$,
is the space of linear
and continuous forms on $\Omega^{n-k}_c(M;\C)$. If $u \in \mathscr{D}'_k(M;\C)$ and $\varphi \in \Omega^{n-k}_c(M;\C)$ 
we denote by $\langle u | \varphi \rangle$ such a duality.

Now, keeping in mind the $L^2$-product, for $u \in \mathscr{D}'_k(M;\C)$ and $\varphi \in \Omega^k_c(M;\C)$ we define the $\langle \cdot, \cdot \rangle$-product between them as 
\begin{equation}\label{duality}
\langle u,\varphi \rangle:=\langle u  \, | \ast \overline{\varphi} \rangle. 
\end{equation}

Furthermore, if $f$ is a differential form of
degree $k$ on $M$ with $L_{\mathrm{loc}}^1$ coefficients, we can associate with $f$ the $k$-current $u_f$ defined by
\[
\langle u_f | \varphi \rangle:=\int_M f \wedge \varphi, \quad \varphi \in \Omega_c^{n-k}(M).
\]
Therefore, as in the scalar case (since $f \mapsto u_f$ is injective),
with an abuse of notation, we may write 
\[
\Omega_c^k(M) \subseteq L^2(M;\Lambda^kT^\ast M_\C) \subseteq \mathscr{D}'_{k}(M;\C). 
\]
Note in particular that, if $f \in L^2(M;\Lambda^k T^\ast M_\C)$ and $\varphi \in \Omega_c^k(M)$ one has
\[
\langle f , \varphi \rangle = \langle f, \varphi \rangle_{L^2}.
\]

Finally, the exterior derivative $d$, the Hodge star operator $\ast$,
and the operator $d^\ast$ extend to currents by duality.
For a $k$-current $u$, they are defined by
\[
\begin{aligned}
\langle du \mid \varphi\rangle
&:=(-1)^{k+1}\langle u \mid d\varphi\rangle,
&& \varphi\in\Omega_c^{n-k-1}(M;\mathbb C),\\
\langle \ast u \mid \varphi\rangle
&:=(-1)^{k(n-k)}\langle u \mid \ast\varphi\rangle,
&& \varphi\in\Omega_c^{k}(M;\mathbb C),\\
\langle d^\ast u \mid \varphi\rangle
&:=(-1)^{n(k+1)+k+1}\langle u \mid \ast d \ast\varphi\rangle,
&& \varphi\in\Omega_c^{n-k+1}(M;\mathbb C).
\end{aligned}
\]
Thus, $du$, $\ast u$, and $d^\ast u$ are currents of degrees
$k+1$, $n-k$, and $k-1$, respectively.
\subsection{Bessel Functions}\label{sub.Bessel}
In this subsection we recall the definition and some asymptotic properties of some special Bessel functions. In the following, for $z\in \C \setminus \lbrace 0 \rbrace$ we use the principal value $-\pi<\arg z\leq\pi$ and, for $\nu \in \C$, define $z^\nu=\exp\bigl(\nu(\log|z|+i\arg z)\bigr)$.

Under this notation, \textit{the Bessel function of the first kind of order $\nu \in \C$} is defined as 
\[
J_\nu(z):=\sum_{k=0}^{+\infty}\frac{(-1)^k}{\Gamma(k+1)\Gamma(k+\nu+1)}\Bigl(\frac{z}{2}\Bigr)^{\nu+2k}, \quad z \in \mathbb{C},
\] 
where $\Gamma$ is the Gamma function. Since in this work we will deal with Bessel-type equations of the form 
\begin{equation}\label{eq.imBessel}
g''(r)+\frac{1}{r} g'(r)-\Bigl(1+\frac{\nu^2}{r^2}\Bigr)g(r)=0, \quad \nu \in \C,
\end{equation}
it is useful to work with the so-called  Bessel functions of imaginary argument, that are defined as follows. 
For $\nu \in \C$,  the \textit{Bessel function $I_\nu$} is defined as
\[
I_\nu(z)=\sum_{k=0}^{+\infty} \frac{1}{\Gamma(k+1)\Gamma(k+\nu+1)}\Bigl(\frac{z}{2}\Bigr)^{\nu+2k}, \quad z \in \C, 
\]
and the relation with the standard Bessel functions $J_\nu$ (and the reason for which they are called Bessel functions of imaginary argument) is that
\[
\begin{cases}
    I_\nu(z)=e^{-\frac{\pi}{2}\nu  i}J_\nu(ze^{\frac{\pi}{2}i}), \quad -\pi < \arg \, z \leq\frac{\pi}{2}, \\
    I_\nu(z)=e^{\frac{3}{2}\pi\nu  i}J_\nu(ze^{-\frac{3}{2}\pi i}), \quad \frac{\pi}{2} < \arg \, z \leq\pi.
\end{cases}
\]
Through the function $I_\nu(z)$, we also define \textit{the Bessel function $K_\nu$} as 
\[
K_\nu(z)=\frac{\pi}{2}\frac{I_{-\nu}(z)-I_\nu(z)}{\sin(\nu\pi)}, \quad \nu \notin \mathbb{Z}, \ \ z \in \C,
\]
and
\[
K_n(z)=\lim_{\nu \rightarrow n}K_\nu (z), \quad n \in \mathbb{Z}, \ \ z \in \C.
\]
For every $\nu\in\mathbb C$, the functions $I_\nu$ and $K_\nu$ form a fundamental system of solutions of \eqref{eq.imBessel} on $(0,\infty)$, since their Wronskian satisfies
$\cW(I_\nu,K_\nu)(r)=-1/r$ for every $r>0$ (see \cite{Wa}, p. 80). 

Finally, these functions satisfy the next asymptotic properties (see \cite{Wa}, pp. 202-203 and pp. 77-80).
\begin{proposition}\label{prop.asympt}
For all $\nu\geq 0$, we have 
\[
I_{\nu}(r) \sim \frac{1}{\sqrt{2\pi r}}e^r, \quad K_{\nu}(r) \sim \sqrt{\frac{\pi}{2r}}e^{-r}, \quad r \rightarrow +\infty,
\] 
and for $\nu>0$,
\[
I_\nu(r) \sim \frac{r^\nu}{2^\nu \Gamma(\nu+1)} , \quad K_{\nu}(r) \sim 2^{\nu-1}\Gamma(\nu)r^{-\nu}, \quad r \rightarrow 0^+.
\]
\end{proposition}

\section{Proof of the main theorems}\label{sec.proofs}
Having introduced all the necessary preliminary notions, we are now in a position to prove the main theorems stated in the introduction.
\subsection{Proof of Theorem \ref{theo.WP2}}\label{subsec.maintheo2}
The aim of this subsection is to prove Theorem \ref{theo.WP2}, namely the well-posedness result for the Cauchy problem
\begin{equation}\label{mainprob2}
\begin{cases}
\partial_t 
\begin{pmatrix}
    E \\
    B
\end{pmatrix}+
\begin{pmatrix}
0 & -d^\ast \\
d & 0
\end{pmatrix}
\begin{pmatrix}
    E \\
    B
\end{pmatrix}
=0 \quad \text{in} \  \ \R\times \mathrm{C}(\mathbb{S}^1_\alpha)

\vspace{2mm}

\\

\begin{pmatrix}
    E(0,\cdot)\\
    B(0,\cdot)
\end{pmatrix}=
\begin{pmatrix}
E_0 \\
B_0 
\end{pmatrix} \quad \text{in} \ \ \mathrm{C}(\mathbb{S}^1_\alpha).
\end{cases}
\end{equation}
To study this problem we define the operator $A_2$ by 
\[
\begin{split}
A_2:\mathscr{D}'_1(\mathrm{C}(\mathbb{S}^1_\alpha);\C&) \times \mathscr{D}'_2(\mathrm{C}(\mathbb{S}^1_\alpha);\C) \rightarrow \mathscr{D}'_1(\mathrm{C}(\mathbb{S}^1_\alpha);\C) \times \mathscr{D}'_2(\mathrm{C}(\mathbb{S}^1_\alpha);\C)\\
&v=
\begin{pmatrix}
E \\
B
\end{pmatrix}
\mapsto A_2v=i
\begin{pmatrix}
0 & -d^\ast \\
d & 0
\end{pmatrix}
\begin{pmatrix}
E \\
B
\end{pmatrix},
\end{split}
\]
so that, we may rewrite \eqref{mainprob2}, as
\begin{equation*}
\begin{cases}
\partial_t u -iA_2u=0 \\
u(0,\cdot)=u_0,
\end{cases}
\end{equation*}
where $u_0=(E_0,B_0)$. Recall that the Hilbert space $\cH_2$ is defined by  
\[
\cH_2=L^2(\mathrm{C}(\mathbb{S}^1_\alpha);\Lambda^1T^\ast \mathrm{C}(\mathbb{S}^1_\alpha)_\C) \oplus L^2(\mathrm{C}(\mathbb{S}^1_\alpha); \Lambda^2T^\ast \mathrm{C}(\mathbb{S}^1_\alpha)_\C).
\] 
Therefore, an element $v \in \cH_2$ has the form $v=(E,B)$, where 
\[
E=E_r dr +E_\theta rd\theta, \quad B=B_{r\theta}dr \wedge rd\theta, 
\]
for some $E_{r},E_{\theta},B_{r\theta} \in L^2(\mathrm{C}(\mathbb{S}^1_\alpha);\C)$. Finally, we denote 
\begin{equation}\label{eq.defD20}
\begin{split}
D_2^0&:=\Omega^1_c(\mathrm{C}(\mathbb{S}^1_\alpha);\C)\times \Omega^2_c(\mathrm{C}(\mathbb{S}^1_\alpha);\C)\\
\mathscr{D}'_2&:=\mathscr{D}'_1(\mathrm{C}(\mathbb{S}^1_\alpha);\C) \times \mathscr{D}'_2(\mathrm{C}(\mathbb{S}^1_\alpha);\C)\\
\end{split}
\end{equation}
for which (recall Section \ref{sec.pre})
\[
D_2^0\subseteq \cH_2 \subseteq \mathscr{D}'_2.
\]
If $v=(E,B) \in \mathscr{D}'_2$
and $\varphi=(\varphi_1,\varphi_2) \in D_2^0$ 
we define (recall the duality \eqref{duality})
\[
\langle v, \varphi \rangle :=\langle E,\varphi_1 \rangle + \langle B,\varphi_2 \rangle
\]
and 
\[
\langle \varphi, v \rangle:=\overline{\langle v, \varphi \rangle}.
\]
We hence study the problem
\begin{equation}\label{mainprobn2tilde}
\begin{cases}
\partial_t u -iA_2u=0 \\
u(0,\cdot)=u_0.
\end{cases}
\end{equation}
To this end we study the properties of the operator 
\[
A^0_2:D_2^0\subseteq \cH_2 \rightarrow \cH_2, 
\]
where $D_2^0$ is defined in \eqref{eq.defD20} and $A_2^0={A_2}_{|_{D_2^0}}$.
In order to prove Theorem \ref{theo.WP2} the first step  
is to prove that such operator is symmetric, namely the following proposition.
\begin{proposition}
The operator $(A_2^0,D_2^0)$ is symmetric, that is
\[
\langle A_2^0v,v' \rangle_{L^2}=\langle v,A_2^0v' \rangle_{L^2}, \quad \forall v,v' \in D_2^0.
\]
\end{proposition}
\begin{proof}
For all $v=(E,B),v'=(E',B') \in D_2^0$
we have 
\[
\begin{split}
\langle A_2^0v,v' \rangle_{L^2}&=\Bigl\langle
\begin{pmatrix}
0 & -id^\ast \\
id & 0
\end{pmatrix}
\begin{pmatrix}
E \\
B
\end{pmatrix},
\begin{pmatrix}
E' \\
B'
\end{pmatrix}
\Bigr\rangle_{L^2} \\
&=\langle -id^\ast B,E' \rangle_{L^2}+\langle idE,B' \rangle_{L^2}\\
&=\langle B,idE' \rangle_{L^2}- \langle E,id^\ast B' \rangle_{L^2} \\
&=\Bigr\langle
\begin{pmatrix}
E \\
B
\end{pmatrix}
,\begin{pmatrix}
0 & -id^\ast \\
id & 0
\end{pmatrix}
\begin{pmatrix}
E' \\
B'
\end{pmatrix}
\Bigr\rangle_{L^2}=\langle v,A_2^0v' \rangle_{L^2}.
\end{split}
\]
\end{proof}
Next, to prove the self-adjointness property 
the idea is to use the characterization given in Theorem \ref{theoremRS} 
and with this in mind we give the following key result.  
\begin{theorem}\label{RStildeA}
Let $A_2$ be the operator defined above. 
Then, if $v \in \cH_2$ satisfies 
\[
(A_2+iI)v=0 \quad \text{or} \quad (A_2-iI)v=0
\]  
we must have $v=0$.
\end{theorem}
\begin{proof}
We begin to study the equation 
\begin{equation}\label{eq.A-1}
(A_2+iI)v=0.
\end{equation}
The goal is to show that 
\[
\text{if} \ v \in \cH_2 \ \text{satisfies} \ (A_2+iI)v=0 \Longrightarrow v=0.
\] 
To do so, we start with the following lemma that provides a useful way to study equation
\eqref{eq.A-1} in coordinates.  
\begin{lemma}
Let $v=(E,B) \in \cH_2$ with $E=E_rdr+E_\theta rd\theta$
and $B=B_{r\theta}dr \wedge rd\theta$.
Then \eqref{eq.A-1} holds if and only if
\begin{equation}\label{eq.ErEthetaBrtheta}
\begin{cases}
E_r=\frac{1}{r}\partial_\theta B_{r\theta}\\
E_\theta=-\partial_r B_{r\theta}\\
B_{r\theta}=-\partial_r E_\theta -\frac{1}{r}E_\theta +\frac{1}{r}\partial_\theta E_r. 
\end{cases}
\end{equation}
\end{lemma}
\begin{proof}
Recall that $(A_2+iI)v=0$ corresponds to  
\[
\begin{pmatrix}
0 & -d^\ast \\
d & 0
\end{pmatrix}
\begin{pmatrix}
E \\
B
\end{pmatrix}
=\begin{pmatrix}
-E \\
-B
\end{pmatrix}.
\]
Hence, to prove the lemma it is sufficient to notice that 
\[
\begin{split}
dE&=-\partial_\theta E_r dr \wedge d\theta+(r\partial_rE_\theta+E_\theta)dr\wedge d\theta \\
&=(r\partial_rE_\theta+E_\theta-\partial_\theta E_r)dr \wedge d\theta\\
&=(\partial_rE_\theta+\frac{1}{r}E_\theta-\frac{1}{r}\partial_\theta E_r)dr \wedge rd\theta
\end{split} 
\]
and 
\[
\begin{split}
-d^\ast B&=\ast \, d \, \ast \bigl(B_{r\theta}dr\wedge rd\theta\bigr)\\
&=\ast dB_{r\theta}\\
&=\ast (\partial_rB_{r\theta}dr+\partial_\theta B_{r\theta}d\theta) \\
&=\bigl(\partial_rB_{r\theta}\bigr) rd\theta - \frac{1}{r}\partial_\theta B_{r\theta}dr.
\end{split}
\]
\end{proof}
We now return to the proof of Theorem \ref{RStildeA}. We assume that
$E_r,E_\theta,B_{r\theta}\in L^2(\mathrm{C}(\mathbb{S}^1_\alpha);\C)$ solve 
\begin{equation}\label{eq.Q}
\begin{pmatrix}
E_r \\
E_\theta \\
B_{r\theta}
\end{pmatrix}=
\underbrace{
\begin{pmatrix}
0 & 0 & \frac{1}{r}\partial_\theta \\
0 & 0 & -\partial_r \\
\frac{1}{r}\partial_\theta & -\bigl(\partial_r+\frac{1}{r}\bigr) & 0 
\end{pmatrix}}_{=:\mathsf{A}}
\begin{pmatrix}
E_r \\
E_\theta \\
B_{r\theta} 
\end{pmatrix}.
\end{equation}
and we prove that we must have $(E_r,E_\theta,B_{r\theta})=0$.

The idea is to use \emph{the method of separation of variables} and for such purpose recall that the spectrum of $-\Delta_{\mathbb{S}^1_\alpha}$, the (positive) Laplace-Beltrami
operator on $\mathbb{S}^1_\alpha$, is 
\[
\mathrm{Spec}(-\Delta_{\mathbb{S}^1_\alpha})= \Bigl\lbrace \Bigl(\frac{2\pi j}{\alpha}\Bigr)^2; \ j \in \mathbb{Z} \Bigr\rbrace.
\]
Hence, denoting by $\tilde{\mu}_j=2\pi j/\alpha$, we have that the spectrum of $-\Delta_{\mathbb{S}^1_\alpha}$ is $\lbrace \mu_j\rbrace_{j\in \mathbb{Z}}$, with $\mu_j=\tilde{\mu}_j^2$ and the associated system of orthonormal eigenvectors is $\lbrace \phi_j\rbrace_j$, where 
\[
\phi_j(\theta)=\alpha^{-1/2}e^{i\tilde{\mu}_j\theta}, \quad \theta \in \mathbb{S}^1_\alpha.
\]
Thus, we may write 
\[
\begin{pmatrix}
E_r \\
E_\theta \\
B_{r\theta}
\end{pmatrix}=
\begin{pmatrix}
\sum_{j \in \mathbb{Z}} g_{j,1}(r)\phi_j(\theta) 
\vspace{2mm}\\
\sum_{j \in \mathbb{Z}} g_{j,2}(r)\phi_j(\theta) 
\vspace{2mm}\\
\sum_{j \in \mathbb{Z}} g_{j,3}(r)\phi_j(\theta)
\end{pmatrix}
=\sum_{j \in \mathbb{Z}}g_j(r)\phi_j(\theta),
\]
with $g_j \in L^2(\R_+,rdr; \mathbb{C}^3)$, for all $j \in \mathbb{Z}$.
Now, the key point is to note that the $3\times 3$ operator matrix 
$\mathsf{A}$ defined in \eqref{eq.Q} 
acts diagonally, that is 
\[
\mathsf{A}\Bigl(\sum_{j \in \mathbb{Z}}g_j\phi_j(\theta)\Bigr)=\sum_{j \in \mathbb{Z}} (\mathsf{A}_{j}g_j)\phi_j(\theta),
\]
where the operators $\mathsf{A}_j$ are defined by 
\[
L^2(\R_+,rdr; \mathbb{C}^3) \ni g_j(r)\mapsto \mathsf{A}_jg_j(r)=
\begin{pmatrix}
0 & 0 & \frac{1}{r}i\tilde{\mu}_j \\
0 & 0 & -\partial_r \\
\frac{i\tilde{\mu}_j}{r} & -(\partial_r+\frac{1}{r}) & 0 
\end{pmatrix}
\begin{pmatrix}
g_{j,1}(r) \\
g_{j,2}(r) \\
g_{j,3}(r)
\end{pmatrix}.
\] 
Hence, if $E_r,E_\theta,B_{r\theta} \in L^2(\mathrm{C}(\mathbb{S}^1_\alpha))$ solve \eqref{eq.Q},
for all $j \in \mathbb{Z}$, we get
\begin{equation}\label{eq.Q_j}
\begin{cases}
g_{j,1}(r)=\frac{i\tilde{\mu}_jg_{j,3}(r)}{r}\\
g_{j,2}(r)=-g'_{j,3}(r) \\
g_{j,3}(r)=-g'_{j,2}(r)-\frac{g_{j,2}(r)}{r}+\frac{i\tilde{\mu}_jg_{j,1}(r)}{r}.
\end{cases}
\end{equation}
We now work on each $j$ fixed and use the first two equations
to obtain a
\textit{Bessel-type equation} for $g_{j,3}$ as 
\begin{equation}\label{Besselg_3}
g''_{j,3}(r)+\frac{1}{r}g'_{j,3}(r)-\Bigl(1+\frac{\tilde{\mu}_j^2}{r^2}\Bigr)g_{j,3}(r)=0.
\end{equation}
Then, we get that the solutions of \eqref{eq.Q_j} have the form (recall Subsection \ref{sub.Bessel})
\[
\begin{split}
g_{j,1}(r)&=\frac{i\tilde{\mu}_jg_{j,3}(r)}{r}\\
g_{j,2}(r)&=-g'_{j,3}(r),\\
g_{j,3}(r)&=c_{j,1}I_{|\tilde{\mu}_j|}(r)+c_{j,2}K_{|\tilde{\mu}_j|}(r),
\end{split}
\]
with constants $c_{j,1},c_{j,2} \in \mathbb{C}$. Our purpose is to prove that for all $j \in \mathbb{Z}$ 
\[
g_j \in L^2(\R_+,rdr;\mathbb{C}^3) \iff c_{j,1}=c_{j,2}=0.
\]
To this end we use the asymptotic behavior of the imaginary Bessel functions $I_{|\tilde{\mu}_j|}$ and $K_{|\tilde{\mu}_j|}$
for $r \rightarrow 0^+$ and for $r\rightarrow +\infty$ (see Proposition \ref{prop.asympt}).  First of all, we have 
\[
I_{|\tilde{\mu}_j|}(r) \sim \frac{1}{\sqrt{2\pi r}}e^r, \quad K_{|\tilde{\mu}_j|}(r) \sim \sqrt{\frac{\pi}{2r}}e^{-r}, \quad r \rightarrow +\infty.
\]
Hence, if $g_{j,3} \in L^2(\R_+,rdr)$, we must have $c_{j,1}=0$ for all $j \in \mathbb{Z}$.
Furthermore, if $|\tilde{\mu}_j|>0$ we have 
\[
K_{|\tilde{\mu}_j|}(r) \sim 2^{|\tilde{\mu}_j|-1}\Gamma(|\tilde{\mu}_j|)r^{-|\tilde{\mu}_j|}, \quad r \rightarrow 0^+,
\]
and since 
\[
g_{j,1}(r)=i\tilde{\mu}_jc_{j,2}K_{|\tilde{\mu}_j|}(r)r^{-1},
\]
if $g_{j,1}(r) \in L^2(\R_+;rdr)$ we must have $c_{j,2}=0$.

The only case which remains to examine is the case $\tilde{\mu}_j=0$, namely the case $j=0$. In this case we exploit the fact that $K_0'(r)=-K_1(r)$ (see \cite{Wa}, p. 79) to get 
\[
g_{0,2}(r)=-c_{0,2}K_0'(r)=c_{0,2}K_1(r)\sim \frac{c_{0,2}}{r}, \quad r \rightarrow 0^+,
\]
which implies that $g_{0,2}(r) \in L^2(\R_+,rdr)$ if and only if $c_{0,2}=0$. 

Analogously, if we consider the equation 
\[
(A_2-iI)v=0
\]
instead of \eqref{eq.Q_j}, we obtain the system
\begin{equation*}
\begin{cases}
g_{j,1}(r)=-\frac{i\tilde{\mu}_jg_{j,3}(r)}{r}\\
g_{j,2}(r)=g'_{j,3}(r) \\
g_{j,3}(r)=g'_{j,2}(r)+\frac{1}{r} g_{j,2}(r)-\frac{i\tilde{\mu}_jg_{j,1}(r)}{r},
\end{cases}
\end{equation*}
that leads to the same \emph{Bessel type equation} (see \eqref{Besselg_3}) 
and then the same argument applies.

In conclusion we proved that if $(A_2+iI)v=0$ or $(A_2-iI)v=0$,
with $v=(E,B) \in \cH_2$, we must have $g_{j,3}=0$ and consequently (recall \eqref{eq.Q_j}) $g_{j,1}=0$ and $g_{j,2}=0$ for each $j \in \mathbb{Z}$, which in turn yields $v=0$.
This concludes the proof.
\end{proof}

We are now ready to prove that $(A_2^0,D_2^0)$, the restriction of $A_2$ on
smooth and compactly supported forms, is essentially self-adjoint.

\begin{theorem}\label{theo.esself}
The operator $A_2^0:D(A_2^0) \subseteq \cH_2 \rightarrow \cH_2$ 
is essentially self-adjoint and its closure $(A_{2,\min},D_{\min}(A_2))$ coincides 
with the restriction of $A_2$ to the set 
\begin{equation}\label{eq.D_A0}
D_{\max}(A_2):= \bigl\lbrace v \in \cH_2; \ A_2v \in \cH_2\bigr\rbrace.
\end{equation}
\end{theorem}
\begin{proof}
First of all, we note that 
\begin{equation}\label{eq.distributionduality}
\langle A_2v,\varphi\rangle =\langle v,A_2\varphi \rangle, \quad \forall v \in \mathscr{D}'_2, \quad \forall \varphi \in D_2^0.
\end{equation}
Therefore,
we have that $D_{\max}(A_2) \subseteq D((A_2^0)^\ast)$.
Conversely, if $v \in D((A_2^0)^\ast)$, by definition of $D((A_2^0)^\ast)$, there exists $f \in \cH_2$
such that 
\[
\langle A_2\varphi,v\rangle=\langle \varphi,f \rangle, \quad \forall \varphi \in D_2^0.
\]
Hence, by \eqref{eq.distributionduality} we have $f=A_2v$ and then $v \in D_{\max}(A_2)$. 
Moreover, again by \eqref{eq.distributionduality} it is clear that 
\[
{A_2}_{|_{D_{\max}(A_2)}}={(A_2^0)^\ast}_{|_{D_{\max}(A_2)}}
\]
and then
\[
\mathrm{Ker}((A_2^0)^\ast\pm iI)=\Bigl\lbrace v \in \cH_2; \ (A_2\pm iI)v=0 \Bigr\rbrace.
\]
Therefore, by Theorem \ref{RStildeA} and Theorem \ref{theoremRS} we obtain that the operator $A_2^0$ is essentially self-adjoint, and moreover, on denoting with $(A_{2,\min},D_{\min}(A_2))$ its closure, we have that 
\[
D_{\min}(A_2)=D(\overline{A_2^0})=D(\overline{A_2^0}^\ast)=D((A_2^0)^\ast)=D_{\max}(A_2). 
\]
\end{proof}
Under this notation, thanks to these auxiliary theorems we are in a position to prove Theorem \ref{theo.WP2}.
\begin{proof}[Proof of Theorem \ref{theo.WP2}]
Let $A_{2,\max}:D_{\mathrm{max}}(A_2)\subseteq \cH_2 \rightarrow \cH_2$ be the restriction of the Maxwell operator
\[
A_2=i\begin{pmatrix}
0 & -d^\ast \\
d & 0 
\end{pmatrix}
\]
defined on 
\[
\begin{split}
D_{\mathrm{max}}(A_2)&=\lbrace v \in \cH_2; \: A_2v \in \cH_2 \rbrace\\
&=\bigl\lbrace (E,B) \in \cH_2; \; dE \in L^2(\mathrm{C}(\mathbb{S}^1_\alpha);\Lambda^2T^\ast \mathrm{C}(\mathbb{S}^1_\alpha)_\C), \,  d^\ast B \in L^2(\mathrm{C}(\mathbb{S}^1_\alpha);\Lambda^1T^\ast \mathrm{C}(\mathbb{S}^1_\alpha)_\C) \bigr\rbrace.
\end{split}
\]

By Theorem \ref{theo.esself} the operator
$(A_{2,\min},D_{\min}(A_2))=(A_{2,\max},D_{\mathrm{max}}(A_2))$ is self-adjoint and hence, by Theorem VIII.7 in \cite{RS} 
there exists a strongly continuous one-parameter unitary group $(U(t))_{t\in \R}$, defined through the spectral theorem by $U(t)=e^{itA_{2,\max}}$,
such that 
\[
u:=
\begin{pmatrix}
    E \\
    B
\end{pmatrix}:=
U(\cdot)u_0, \quad u_0=
\begin{pmatrix}
    E_0 \\
    B_0
\end{pmatrix} \in D_{\max}(A_2)=D_2,
\]
is the unique solution of \eqref{mainprobn2tilde}. Then, since the latter is equivalent to \eqref{mainprob2maintheo} we obtain a unique solution of such a problem. The property \eqref{eq.stability2} follows from the fact that $U(t)$ is unitary for all $t\in \R$. 

Finally, we have 
\[
\partial_t d^\ast E=(d^\ast)^2 B=0,
\]
and so if $d^\ast E_0=0$ we get that $d^\ast E(t,\cdot)=0$ for each $t \in \R$. This concludes the proof of Theorem \ref{theo.WP2}.
\end{proof}

\subsection{Proof of Theorem \ref{theo.WP3} and Theorem \ref{theo.nonsa}}
We next prove the theorems in the $3d$ framework. In this direction, our first aim is to use the Hodge decomposition theorem (see Theorem \ref{theo.Hodge}) to obtain a global decomposition of the space of $L^2$ $1$-forms on $\mathrm{C}(N)$ and to compute the action of $\mathsf{C}=\ast d$ on the resulting subspaces. The first step toward this purpose is the following proposition.
\begin{proposition}
    Let $F \in \Omega_c^1(\mathrm{C}(N);\C)$ of the form $F=\omega(r,y) dr+\theta(r,y)$, with $\omega(r,\cdot) \in C^\infty(N)$, $\theta(r,\cdot) \in \Omega^1(N)$. Then 
    \begin{equation}\label{eq.CF}
    \mathsf{C}F= r^{-2}(\ast_Nd_N \theta)dr+\ast_N(\partial_r \theta-d_N \omega).
    \end{equation}
\end{proposition}
\begin{proof}
    Let $F=\omega(r,y) dr+\theta(r,y) \in \Omega_c^1(\mathrm{C}(N);\C)$. To compute the action of the operator $\mathsf{C}$ on $F$ we first note that
\[
\ast d (\omega dr)=\ast(d_N \omega \wedge dr)=-\ast(dr \wedge d_N \omega), 
\]
and 
\[
\ast d \theta=\ast (dr \wedge \partial_r \theta +d_N \theta),
\]
which lead to
\[
\mathsf{C} F= \ast d F=\ast (dr \wedge (\partial_r \theta -d_N \omega)+d_N \theta).
\]
Next, we compute the action of the $\ast$-Hodge operator locally. If we denote  $\varrho=\partial_r \theta -d_N \omega \in \Omega^1(\mathrm{C}(N);\C)$ and we choose a local positive oriented orthonormal coframe $e_1,e_2$ of $T^\ast U \cong U \times \R^2$, with $U\subseteq N$ local open set, we locally have 
\[
\varrho(r,y)=\varrho_1(r,y)re_1+\varrho_2(r,y)re_2,
\]
so that 
\begin{equation}\label{eq.star1}
\ast (dr \wedge \varrho)=\varrho_1(r,y)re_2-\varrho_2(r,y)re_1=\ast_N \varrho(r,y),
\end{equation}
and finally, 
\begin{equation}\label{eq.star2}
\ast d_N \theta=r^{-2}(\ast_N d_N \theta)dr. 
\end{equation}
Therefore, by \eqref{eq.star1} and \eqref{eq.star2}, we obtain
\[
\mathsf{C}F= r^{-2}(\ast_Nd_N \theta)dr+\ast_N(\partial_r \theta-d_N \omega),
\]
which proves \eqref{eq.CF}.
\end{proof}
Next, we notice that the Hodge decomposition Theorem \ref{theo.Hodge} at degree $1$ for $N$ reads as 
\begin{equation}\label{eq.HKN0}
\Omega^1(N;\C)=d\Omega^0(N;\C)\oplus \mathscr{H}^1(N;\C)\oplus d^\ast \Omega^2(N;\C),
\end{equation}
and then taking the closure (with respect to the $L^2$ topology)
\begin{equation}\label{eq.HKN}
L^2(N;\Lambda^1T^\ast N_\C)=\overline{d\Omega^0(N;\C)}\oplus \mathscr{H}^1(N;\C)\oplus \overline{d^\ast \Omega^2(N;\C)}.
\end{equation}

We now consider the orthonormal basis of eigenfunctions $\lbrace \phi_j \rbrace_{j\geq 0} \subseteq L^2(N;\C)$ of the (positive) Laplace-Beltrami operator  
\[
-\Delta_N \phi_j=\mu_j\phi_j,
\]
where 
\[
0=\mu_0<\mu_1\leq \mu_2\leq \dots,
\]
and define for $\mu_j>0$ (note also that $d_N\phi_0=0$, since $\phi_0$ is constant) the corresponding closed and co-closed $1$-forms (which due to the decomposition \eqref{eq.HKN} will lead to an orthonormal basis of $L^2(N;\Lambda^1T^\ast N_\C)$) by 
\[
\varphi_j=\mu_j^{-1/2}d_N\phi_j, \quad \psi_j=\mu_j^{-1/2}\ast_N d_N\phi_j=-\mu_j^{-1/2}d^\ast_N \ast \phi_j.
\]
Moreover, in the following we denote by $\chi_1,\dots,\chi_m$ a fixed orthonormal basis of the (finite) dimensional space $\mathscr{H}^1(N;\C)$.
\begin{remark}
Let $F \in \Omega_c^1(\mathrm{C}(N))$. We have
\[
F=\omega(r,y)dr+\theta(r,y), 
\]
with $\omega(r,\cdot) \in C^\infty(N)$, $\theta(r,\cdot) \in \Omega^1(N)$.
Hence, by \eqref{eq.HKN0}, for all $r \in \R_+$, we may write 
\[
\theta(r,\cdot)= \sum_{j\geq 1} \theta_j(r,\cdot)+\theta_H, 
\]
where 
\[
\theta_j(r,\cdot)=c_{j,1}r\varphi_j+c_{j,2}r\psi_j, \quad \theta_H(r,\cdot)=\sum_{\ell=1}^m c_{\ell,H}r\chi_\ell 
\]
$c_{j,1},c_{j,2},c_{\ell,H} \in \C$. 
\end{remark}

The key point in our argument (i.e. to prove Theorems \ref{theo.WP3}, \ref{theo.nonsa} and \ref{theo.charsa}) is to show that the operator $\mathsf{C}$ preserves the harmonic and non-harmonic components of $L^2$ $1$-forms. This is done in the next lemma. 
\begin{lemma}\label{lem.CFj}
    Let $F \in L^2(\mathrm{C}(N); \Lambda^1T^\ast \mathrm{C}(N)_\C)$. Then, we may write
    \[
    F=F_0+\sum_{j\geq 1}F_j+F_H, 
    \]
    with 
    \[
    F_0=f_{0}(r)\phi_0dr, \ \     F_j=f_{j,1}(r)\phi_jdr+rf_{j,2}(r)\varphi_j+rf_{j,3}(r)\psi_j, \ \ F_H=\sum_{\ell=1}^m rh_\ell(r)\chi_\ell. 
    \]
    for $f_0,f_{j,1},f_{j,2},f_{j,3}, h_\ell  \in L^2(\R_+,r^2dr)$. Furthermore, we have
    \begin{equation}\label{eq.CFsum}
    \mathsf{C}F=\sum_{j\geq 1} \mathsf{C}F_j+\mathsf{C}F_H,
    \end{equation}
    as $1$-currents, where 
    \begin{equation}\label{eq.CFj}
    \mathsf{C} F_j=-\sqrt{\mu_j} r^{-1}f_{j,3}(r)\phi_j dr-(f_{j,3}(r)+rf_{j,3}'(r))\varphi_j+(f_{j,2}(r)+rf_{j,2}'(r)-\sqrt{\mu_j}f_{j,1}(r))\psi_j,
    \end{equation}
    and 
    \begin{equation}\label{eq.defJ}
    \mathsf{C} F_H=\sum_{i=1}^m \Bigl(\sum_{\ell=1}^mJ_{i\ell}(h_\ell(r)+rh_\ell'(r))\Bigr)\chi_i, 
    \end{equation}
    for some complex matrix $J=(J_{i\ell})_{i,\ell=1,\dots,m}$.
\end{lemma}
\begin{proof}
The goal is to prove \eqref{eq.CFsum} and \eqref{eq.CFj}. First of all note that, since 
\[
F=\sum_{j \geq 0}F_j+F_H, \quad \text{in} \ L^2(\mathrm{C}(N);\Lambda^1 T^\ast \mathrm{C}(N)_\C),
\]
we have in the sense of distribution (i.e. as $1$-currents)
\[
\mathsf{C} F=\sum_{j \geq 0} \mathsf{C} F_j+\mathsf{C} F_H,
\]
and, moreover, due to $d_N\phi_0=0$, which in turn yields $\mathsf{C} F_0=0$, we get 
\[
\mathsf{C} F=\sum_{j \geq 0}\mathsf{C} F_j+\mathsf{C} F_H=\sum_{j \geq 1}\mathsf{C} F_j+\mathsf{C} F_H.
\]
Hence, to conclude the proof of the lemma, it remains to calculate the action of $\mathsf{C}$ on the $1$-forms $F_j=f_{j,1}(r)\phi_jdr+rf_{j,2}(r)\varphi_j+rf_{j,3}(r)\psi_j$ and on $F_H$. By \eqref{eq.CF} we have
    \begin{equation}\label{eq.CFjproof}
    \begin{split}
    \mathsf{C}F_j&=r^{-1}f_{j,3}(r)(\ast_Nd_N\psi_j)dr\\
    &\quad +\ast_N(f_{j,2}(r)\varphi_j+rf_{j,2}'(r)\varphi_j+f_{j,3}(r)\psi_j+rf_{j,3}'(r)\psi_j-f_{j,1}(r)d_N \phi_j),
    \end{split}
    \end{equation}
    and so, to obtain \eqref{eq.CFj}, it is sufficient to observe that
    \[
    \ast_Nd_N\psi_j=\mu_j^{-1/2}\ast_N d_N\ast_N d_N \phi_j=\mu_j^{-1/2}(-d^\ast_Nd_N) \phi_j=\mu_j^{-1/2}(\Delta_N)\phi_j=-\sqrt{\mu_j}\phi_j,
    \]
    and
    \[
    \ast_N \varphi_j=\psi_j, \quad \ast_N \psi_j=-\varphi_j, \quad \ast_N d_N \phi_j=\sqrt{\mu_j} \psi_j,
    \]
    which, when substituted in \eqref{eq.CFjproof}, yield
    \[
    \mathsf{C} F_j=-\sqrt{\mu_j} r^{-1}f_{j,3}(r)\phi_j dr-(f_{j,3}(r)+rf_{j,3}'(r))\varphi_j+(f_{j,2}(r)+rf_{j,2}'(r)-\sqrt{\mu_j}f_{j,1}(r))\psi_j.
    \]
    Finally, if $F_H=\sum_{\ell=1}^m rh_\ell(r)\chi_\ell$, due to $d_N \chi_\ell=0$, by \eqref{eq.CF} we have 
    \begin{equation}\label{eq.compCH}
    \begin{split}
    \mathsf{C} F_H&= \ast_N \Bigl(\sum_{\ell=1}^m (h_\ell(r)+rh_\ell'(r))\chi_\ell\Bigr)\\
    &=\sum_{\ell=1}^m\Bigl((h_\ell(r)+rh_\ell'(r))\sum_{i=1}^mJ_{i\ell}\chi_i\Bigr) \\
    &= \sum_{i=1}^m \Bigl(\sum_{\ell=1}^mJ_{i\ell}(h_\ell(r)+rh_\ell'(r))\Bigr)\chi_i, 
    \end{split}
    \end{equation}
    for some complex matrix $J=(J_{i\ell})_{i,\ell=1,\dots,m}$.
\end{proof}

Now, recall that our first goal is to establish the well-posedness for the Cauchy problem
\begin{equation}\label{eq.MaxwellC}
\begin{cases}
\partial_t
\begin{pmatrix}
E\\
B
\end{pmatrix}
+
\begin{pmatrix}
0&-\mathsf{C}\\
\mathsf{C}&0
\end{pmatrix}
\begin{pmatrix}
E\\
B
\end{pmatrix}
=0
\vspace{1mm}
\\
\begin{pmatrix}
E(0,\cdot)\\
B(0,\cdot)
\end{pmatrix}
=
\begin{pmatrix}
E_0\\
B_0
\end{pmatrix},
\end{cases}
\end{equation}
where $E_0,B_0\in L^2(\mathrm{C}(N);\Lambda^1T^\ast \mathrm{C}(N)_\C)$ and recall that the Hilbert space under consideration is 
\[
\cH_3=L^2(\mathrm{C}(N);\Lambda^1T^\ast \mathrm{C}(N)_\C)\oplus L^2(\mathrm{C}(N);\Lambda^1T^\ast \mathrm{C}(N)_\C).
\]
Furthermore, we denote 
\begin{equation}\label{eq.defD30}
\begin{split}
D_3^0&:=\Omega^1_c(\mathrm{C}(N);\C)\times \Omega^1_c(\mathrm{C}(N);\C)\\
\mathscr{D}'_3&:=\mathscr{D}'_1(\mathrm{C}(N);\C) \times \mathscr{D}'_1(\mathrm{C}(N);\C)
\end{split}
\end{equation}
so that, as before,
\[
D_3^0\subseteq \cH_3 \subseteq \mathscr{D}'_3.
\]
Hence, by defining
\begin{equation}\label{eq.defA3}
A_3:\mathscr{D}'_3\rightarrow\mathscr{D}'_3,\quad
v=\begin{pmatrix}E\\B\end{pmatrix}
\mapsto A_3v=i
\begin{pmatrix}
0&-\mathsf{C}\\
\mathsf{C}&0
\end{pmatrix}
\begin{pmatrix}
E\\
B
\end{pmatrix},
\end{equation}
we may rewrite the Cauchy problem as 
\[
\begin{cases}
    \partial_t u - iA_3u=0 \quad \text{in \ \ $\R\times \mathrm{C}(N)$} \\
    u(0,\cdot)=u_0 \quad \text{in \ \  $\mathrm{C}(N)$},
\end{cases}
\]
where $u_0=(E_0,B_0) \in \cH_3$ and $A_3$ is defined as in \eqref{eq.defA3}, in the case of $\mathscr{H}^1(N;\C)=\{0\}$. As before we consider its restriction to smooth forms, defined in this case by   
\[
A^0_3:D(A^0_3)\subseteq \cH_3 \rightarrow \cH_3, 
\]
with 
\[
D(A_3^0)=D_3^0, \quad A_3^0={A_3}_{|_{D_3^0}},
\]
and so, as in the $2d$ framework, the first step is the following.
\begin{lemma}
The operator $(A_3^0,D(A_3^0))$ is symmetric. 
\end{lemma}
\begin{proof}
To prove that $(A_3^0,D(A_3^0))$ is symmetric we have to prove that 
\begin{equation}\label{eq.Csymm}
\mathsf{C}:\Omega_c^1(\mathrm{C}(N);\C)\subseteq  L^2(\mathrm{C}(N);\Lambda^1T^\ast \mathrm{C}(N)_\C)\rightarrow L^2(\mathrm{C}(N);\Lambda^1T^\ast \mathrm{C}(N)_\C) 
\end{equation}
is symmetric. Indeed if the latter assertion holds we have 
\[
\begin{split}
\langle A_3^0v,v' \rangle_{L^2}&=\langle -i \mathsf{C} B,E' \rangle_{L^2}+\langle i \mathsf{C} E,B' \rangle_{L^2} \\
&=\langle  B,i\mathsf{C} E' \rangle_{L^2}+\langle E,-i \mathsf{C} B' \rangle_{L^2}\\
&=\langle v,A_3^0v' \rangle_{L^2}, \quad v=(E,B), \; v'=(E',B') \in D(A_3^0).
\end{split}
\]
Hence we prove that the operator \eqref{eq.Csymm} is symmetric. To this end, we note that, if $F,F' \in \Omega_c^1(\mathrm{C}(N);\C)$, we have 
\[
\langle \mathsf{C} F,F' \rangle_{L^2}=\int_{\mathrm{C}(N)}\ast d F \wedge \ast\overline{F'}= \int_{\mathrm{C}(N)}dF \wedge \overline{F'}
\]
and since $\ast^2=(-1)^{2(3-2)}=1$ when acting on $2$-forms, we get 
\[
\langle F, \mathsf{C}F' \rangle=\int_{\mathrm{C}(N)}F \wedge \ast^2\overline{dF'}=\int_{\mathrm{C}(N)}F \wedge \overline{dF'}.
\]
Hence, by Stokes' theorem, we obtain 
\[
\langle \mathsf{C} F, F' \rangle_{L^2}-\langle F, \mathsf{C} F' \rangle_{L^2}=\int_{\mathrm{C}(N)}dF \wedge \overline{F'}-\int_{\mathrm{C}(N)}F \wedge \overline{dF'}=\int_{\mathrm{C}(N)}d(F \wedge \overline{F'})=0.
\]
This concludes the proof of the lemma. 
\end{proof}

We next prove that $A_3$ is essentially self-adjoint. As before, the key result is the following lemma. 

\begin{lemma}\label{lemma.A3}
    If $v \in \cH_3$ satisfies 
    \[
    (A_3\pm iI)v=0, 
    \]
    then $v=0$. 
\end{lemma}
\begin{proof}
Also in this context we focus on the equation 
\begin{equation}\label{eq.ApiuiI}
   (A_3+iI)v=0, 
\end{equation}
the case of $(A_3 -iI)v=0$ follows analogously. We hence have to prove that 
\[
v \in \cH_3, \ (A_3+iI)v=0 \Rightarrow v=0.
\]
In the first place, let us notice that we may rewrite \eqref{eq.ApiuiI} as the system 
\begin{equation}\label{eq.CEB}
\begin{cases}
    \mathsf{C}B=E \\
    \mathsf{C}E=-B.
\end{cases}
\end{equation}
By the Hodge decomposition theorem for $L^2$ (see \eqref{eq.HKN}), since $\mathscr{H}^1(N;\C)=\{0\}$, we may write 
    \[
    E=\sum_{j \geq 0} E_j, \quad B=\sum_{j \geq 0} B_j, 
    \]
    where 
    \begin{equation}\label{eq.E0B0}
    E_0=e_0(r)\phi_0dr, \quad B_0=b_0(r)\phi_0dr,
    \end{equation}
    and, for $j \geq 1$,
    \begin{equation}\label{eq.EjBj}
    E_j=e_{j,1}(r)\phi_jdr+re_{j,2}(r)\varphi_j+re_{j,3}(r)\psi_j, \quad B_j=b_{j,1}(r)\phi_jdr+rb_{j,2}(r)\varphi_j+rb_{j,3}(r)\psi_j,
    \end{equation}
    again for some coefficients $e_0,b_0, e_{j,1},e_{j,2},e_{j,3}, b_{j,1}, b_{j,2}, b_{j,3} \in L^2(\R_+;r^2dr)$.
    Therefore, by Lemma \ref{lem.CFj}, we have that \eqref{eq.CEB} implies that $e_0=b_0=0$ and that, for $j\geq 1$, 
    \begin{equation}\label{eq.systemejbj}
    \begin{cases}
    -\sqrt{\mu_j} r^{-1}b_{j,3}(r)=e_{j,1} \\
    -(b_{j,3}(r)+rb_{j,3}'(r))=re_{j,2}(r) \\
    b_{j,2}(r)+rb_{j,2}'(r)-\sqrt{\mu_j}b_{j,1}(r)=re_{j,3}(r)
    \end{cases}
    \begin{cases}
    -\sqrt{\mu_j} r^{-1}e_{j,3}(r)=-b_{j,1} \\
    -(e_{j,3}(r)+re_{j,3}'(r))=-rb_{j,2}(r) \\
    e_{j,2}(r)+re_{j,2}'(r)-\sqrt{\mu_j}e_{j,1}(r)=-rb_{j,3}(r),
    \end{cases}
    \end{equation} 
    which in turn, by plugging the first and second equations of the second system into the third equation of the first system, leads to 
    \[
    re_{j,3}(r)=\frac{1}{r}e_{j,3}(r)+e_{j,3}'(r)+e_{j,3}'(r)-\frac{1}{r}e_{j,3}(r)+re_{j,3}''(r)-\frac{\mu_j}{r}e_{j,3},
    \]
    and so 
    \[
    e_{j,3}''(r)+\frac{2}{r}e_{j,3}'(r)-\Bigl(1+\frac{\mu_j}{r^2}\Bigr)e_{j,3}(r)=0.
    \]
    Now, if $e_{j,3}(r)=r^{-1/2}w(r)$ we obtain that $w(r)$ solves 
    \[
    w''(r)+\frac{1}{r}w'(r)-\Bigl(1+\frac{\mu_j+\frac{1}{4}}{r^2}\Bigr)w(r)=0, 
    \]
    and hence (with $I_j=I_{\sqrt{\mu_j+1/4}}$ and $K_j=K_{\sqrt{\mu_j+1/4}}$) 
    \[
    e_{j,3}(r)=r^{-1/2}\Bigl(c_{j,1}I_{j}(r)+c_{j,2}K_{j}(r)\Bigr),
    \]
    for some $c_{j,1},c_{j,2} \in \C$.
    Then, since, for all $\nu\geq 0$, 
    \[
    I_{\nu}(r) \sim \frac{1}{\sqrt{2\pi r}}e^r, \quad r \rightarrow +\infty,
    \] 
    we must have $c_{j,1}=0$ for all $j \geq 1$. 
    Moreover, if $c_{j,1}=0$, since, for $\nu>0$
    \[
    K_{\nu}(r) \sim 2^{\nu-1}\Gamma(\nu)r^{-\nu}, \quad r \rightarrow 0^+,
    \]
    we have that 
    \[
    b_{j,1}(r)=\sqrt{\mu_j}c_{j,2}r^{-3/2}K_j(r) \sim 2^{\sqrt{\mu_j+1/4}-1}\Gamma\Bigl(\sqrt{\mu_j+1/4}\Bigr)\sqrt{\mu_j}c_{j,2}r^{-3/2-\sqrt{\mu_j+1/4}}, \quad r \rightarrow 0^+,
    \]
    and so $b_{j,1} \in L^2(\R_+,r^2dr)$ if and only if $c_{j,2}=0$ for all $j \geq 1 $.  In this way, we have proved that, if $v=(E,B) \in \mathcal{H}_3$ satisfies $(A+iI)v=0$, then, with the notation of \eqref{eq.EjBj} we have that $e_{j,3}$ and consequently $b_{j,2}$ and $b_{j,1}$ (see \eqref{eq.systemejbj}) are equal to zero for each $j \geq 1$. Similarly, by substituting the equations for $e_{j,2}$ and $e_{j,1}$ into the last equations of the second system in \eqref{eq.systemejbj}, we get the same Bessel type equations as before, for $b_{j,3}$, namely 
    \[
    b_{j,3}''(r)+\frac{2}{r}b_{j,3}'(r)-\Bigl(1+\frac{\mu_j}{r^2}\Bigr)b_{j,3}(r)=0.
    \]
    Then, by repeating the same argument, we obtain that $b_{j,3}$ and consequently $e_{j,2}$ and $e_{j,1}$ must be zero for each $j \geq 1$. This proves that, if $v \in \cH_3$ solves $(A_3+iI)v=0$, then necessarily $v=0$. As mentioned before the case of the equation $(A_3-iI)v=0$ is analogous. This concludes the proof of the lemma.  
\end{proof}

As a consequence of this lemma, by arguing as in the $2d$-case, by Theorem \ref{theoremRS} we obtain the following result.
\begin{theorem}\label{theo.Dmax3}
The operator $A_3^0:D(A_3^0) \subseteq \cH_3 \rightarrow \cH_3$ 
is essentially self-adjoint and we have (recall $(A_{3,\min},D_{\min}(A_3))=(\overline{A_3^0},D(\overline{A_3^0}))$) \[
(A_{3,\min},D_{\mathrm{min}}(A_3))=(A_{3,\max},D_{\mathrm{max}}(A_3)),
\]
namely the closure of $A_3^0:D(A_3^0) \subseteq \cH_3 \rightarrow \cH_3$  coincides with the operator $A_3$ defined in \eqref{eq.defA3} restricted to the set
\begin{equation}\label{eq.DmaxA3}
D_\mathrm{max}(A_3):= \bigl\lbrace v \in \cH_3; \ A_3v \in \cH_3\bigr\rbrace.
\end{equation}
\end{theorem}

This theorem leads naturally to the proof of Theorem \ref{theo.WP3}.

\begin{proof}[Proof of Theorem \ref{theo.WP3}] The proof is a straightforward consequence of Theorem \ref{theo.Dmax3}, and is the same as that of Theorem \ref{theo.WP2}. In fact
\[
D_{\mathrm{max}}(A_3)=D_3,
\]
and so, by Theorem \ref{theo.Dmax3}, on denoting by $A_{3,\max}$ the restriction of $A_3$ on $D_3$ we have that the operator $(A_{3,\max},D_3)$ is self-adjoint. Thus, by Theorem VIII.7 in \cite{RS}, there exists a strongly continuous one-parameter unitary group $(U(t))_{t \in \R}$ so that 
\[
U(t)
\begin{pmatrix}
    E_0 \\
    B_0
\end{pmatrix}, \quad \begin{pmatrix}
    E_0 \\
    B_0
\end{pmatrix} \in D_3,
\]
solve \eqref{eq.MaxwellCmaintheo}, while, again, \eqref{eq.stability3} follows from the unitarity of $U(t)$, for $t \in \R$. As for \eqref{eq.MaxwellCmaintheodivcond}, it is sufficient to note that
\[
\partial_t d^\ast E= d^\ast \mathsf{C} B=-\ast d^2B=0, \quad \partial_t d^\ast B=-d^\ast \mathsf{C}E=\ast d^2E=0.
\]
\end{proof}

We now consider the general case, without assuming that $\mathscr{H}^1(N;\C)=\{0\}$, and study the self-adjoint extensions of the Maxwell operator $A_3^0:D_3^0\subseteq \cH_3\to\cH_3$ on the cone $\mathrm{C}(N)$. The first result in this direction is Theorem \ref{theo.nonsa} that we prove here. 

\begin{proof}[Proof of Theorem \ref{theo.nonsa}]
We already proved that when $m=0$ the operator $(A_{3,\min},D_{\min}(A_3))$ is self adjoint, and so we consider the case $m>0$. In this case, to prove that $(A_{3,\min},D_{\min}(A_3))$ is not self-adjoint, due to Theorem \ref{theoremRS}, it suffices to show that there exists $0 \neq v=(E,B) \in D((A_3^0)^\ast)$ such that 
\begin{equation}\label{eq.A_3^0ast}
  ((A_3^0)^\ast + iI)v=0.
\end{equation}
To this end we first study the corresponding equation for the operator $\mathsf{C}$ acting on $\mathscr{H}^1(N;\C)$. 

Let $F_H= \sum_{\ell=1}^m rh_\ell(r)\chi_\ell$. By the computation of $C$ on the harmonic components \eqref{eq.compCH}, if we denote by $h=(h_1,\dots,h_m) \in L^2(\R_+,r^2dr;\C^m)$ and $J=(J_{i\ell})_{i,\ell=1,\dots,m} \in \mathsf{M}_m(\C)$, we get that 
\[
(\mathsf{C}\pm iI)F_H=0,
\]
if and only if 
\[
(J(1+r\partial_r)\pm irI)h=0,
\]
which in turn is equivalent to 
\[
\Bigg(J\Bigl(\partial_r+\frac{1}{r}\Bigl)\pm iI\Bigg)h=0.
\]
This reveals a close connection between the Hodge star operator $\ast_N$ and the matrix $J$, which motivates the following notation. Define 
\[
\iota: \C^m \rightarrow \mathscr{H}^1(N;\C), \quad c=\begin{pmatrix}
    c_1 \\
    \vdots\\ 
    c_m 
\end{pmatrix}\mapsto \sum_{\ell=1}^m c_\ell \chi_\ell,
\]
so that 
\[
\ast_N \iota(v)=\iota(Jv).
\]
In other words $J$ represents the action of the operator $\ast_N$ on $1$-forms, and so in particular $J^2=-I$ and $J^\ast=-J$. Hence, we have 
\[
\C^m=W_+ \oplus W_{-},
\]
where $W_\pm:=\mathrm{Ker}(J\mp iI)$. Then, writing $h(r)=h_+(r)+h_-(r)$, with $h_\pm(r) \in W_{\pm}$, from $(J(\partial_r+1/r)+iI)h=0$, we obtain
\[
J\Bigl(h_+'+\frac{1}{r}h_+\Bigr)+J\Bigl(h_-'+\frac{1}{r}h_-\Bigr)+ih_++ih_-=0,
\]
which, due to $W_+ \cap W_-=\lbrace 0 \rbrace$ and $Jh_+=ih_+$, $Jh_-=-ih_-$, yields 
\[
\begin{cases}
    h'_++\frac{1}{r}h_++h_+=0 \\
    h'_-+\frac{1}{r}h_--h_-=0,
\end{cases}
\]
and thus $h_\pm$ must be of the form (cf. Theorem 3.1.4 in \cite{HoV1})
\[
h_+=\frac{e^{-r}}{r}w_+, \ \ h_-=\frac{e^r}{r}w_-, \ \ w_\pm \in W_\pm.
\]
By using this preliminary argument we now prove \eqref{eq.A_3^0ast}. 
To this end we consider $0 \neq w_+ \in W_+$ (which exists due to the fact that complex conjugation interchanges the $\pm i$-eigenspaces of $\ast_N$, and so $\mathrm{dim} W_+>0$), and we define $F \in L^2(\mathrm{C}(N);\Lambda^1T^\ast \mathrm{C}(N)_\C)$ as 
\[
F=\sum_{\ell=1}^m r(e^{-r}/r) w_{+,\ell} \chi_\ell. 
\]
Since $Jw_+=iw_+$ we hence have 
\[
\mathsf{C} F=\ast_N\partial_r (e^{-r}\iota(w_+))=-e^{-r}\ast_N\iota(w_+)=-e^{-r}\iota(Jw_+)=-ie^{-r}\sum_{\ell=1}^mw_{+,\ell}\chi_\ell=-iF,
\]
and so, in particular $\mathsf{C} F \in L^2(\mathrm{C}(N);\Lambda^1T^\ast \mathrm{C}(N)_\C)$.
Hence, since (cf. the proof of Theorem \ref{theo.WP2})
\[
D((A_3^0)^\ast)=\lbrace v=(E,B) \in \cH_3; \; \mathsf{C} E, \, \mathsf{C} B \in L^2(\mathrm{C}(N);\Lambda^1T^\ast \mathrm{C}(N)_\C)\rbrace,
\]
we get that $v=(F,iF) \in D((A_3^0)^\ast)$ and since $A_3^0$ is symmetric
\[
(A_3^0)^\ast \begin{pmatrix}
    F \\
    iF
\end{pmatrix}= 
\begin{pmatrix}
    0 & -i\mathsf{C} \\
    i \mathsf{C} & 0 
\end{pmatrix}\begin{pmatrix}
    F \\
    iF
\end{pmatrix}=\begin{pmatrix}
    \mathsf{C} F \\
    i\mathsf{C} F
\end{pmatrix}= -i\begin{pmatrix}
     F \\
    i F
\end{pmatrix}.
\]
This proves \eqref{eq.A_3^0ast} with $v=(F,iF)$, and leads to the fact that the operator $(A_3^0,D_3^0)$ is not essentially self-adjoint (again by Theorem \ref{theoremRS}).
\end{proof}

Our final goal is to characterize the self-adjoint extensions of the symmetric closed operator (recall \eqref{eq.defA3min})
\[
A_{3,\min}:D(A_{3,\min})\subseteq \cH_3 \rightarrow \cH_3,
\]
using again the relation, with the maximal operator which, once more, is defined as the restriction of $A_3$ to the set
\[
D_{\mathrm{max}}(A_3)=\lbrace v \in \cH_3; \; A_3v \in \cH_3 \rbrace.
\]
The idea is to characterize the minimal domain $D(A_{3,\min})$ through
suitable conditions at the vertex on the harmonic components of the
electric field and the magnetic field (see Lemma \ref{lemma.A30trace}
below) and to provide a simple characterization of the deficiency
subspaces $\mathscr{K}_{\pm}$ in Lemma \ref{lemma.Kpm}. These two
results, combined with Theorem \ref{theoremRS2}, yield the proof of
Theorem \ref{theo.charsa}.

From now on, if $F\in L^2(\mathrm{C}(N);\Lambda^1T^\ast \mathrm{C}(N)_\C)$ is such that $F=F_0+\sum_{j\geq 1} F_j +F_H$ with $F_H=\sum_{\ell=1}^m r f_\ell \chi_\ell$, we denote by 
$f_H=(f_1,\dots,f_m) \in L^2(\R_+,r^2dr;\C^m)$ the corresponding vector of harmonic components. 
Under this notation we prove the next auxiliary lemma. 
\begin{lemma}\label{lemma.tecH1sobolev}
    We have that $(E_H,B_H) \in D_\mathrm{max}(A_3)$ if and only if $re_H,rb_H \in H^1((0,+\infty);\C^m)$. 
\end{lemma}
\begin{proof}
    We first note that $(E_H,B_H) \in D_{\mathrm{max}}(A_3)$ means that $(E_H,B_H) \in \cH_3$ and 
    $\mathsf{C} E_H, \mathsf{C} B_H \in L^2(\mathrm{C}(N);\Lambda^1T^\ast \mathrm{C}(N)_\C)$, which in turn, by reasoning as in the proof of Theorem \ref{theo.nonsa}, is equivalent to 
\begin{equation}\label{eq.JebH}
e_H,b_H, J\Bigl(\partial_r+\frac{1}{r}\Bigr)e_H, \ J\Bigl(\partial_r+\frac{1}{r}\Bigr)b_H \in L^2(\R_+, r^2dr;\C^m). 
\end{equation}
Finally, we note that 
\[
\int_0^\infty |J(e_H'+\frac{1}{r}e_H)|^2r^2dr=\int_0^\infty |J(re_H'+e_H)|^2dr= \int_0^\infty |(re_H)'|^2dr,
\]
and the same holds for $b_H$. Hence \eqref{eq.JebH} is equivalent to $(re_H)', (rb_H)' \in L^2(\R_+,dr;\C^m)$. This concludes the proof.
\end{proof}
In particular, as a consequence of this lemma we have that, if $(E_H,B_H) \in D_{\mathrm{max}}(A_3)$ we have that $re_H,rb_H \in H^1((0,+\infty);\C^m)$ can be extended as continuous functions on $[0,+\infty)$ (see Theorem 8.2 in \cite{B}) and so we can consider their traces $\tau_E,\tau_B \in \C^m$ defined by  
\begin{equation}\label{eq.deftau}
\tau_E=\lim_{r\rightarrow 0^+}re_H(r), \quad \tau_B=\lim_{r\rightarrow 0^+}rb_H(r). 
\end{equation}
These traces characterize the domains of $A_{3,\min}$ as follows. 
\begin{lemma}\label{lemma.A30trace}
We have that 
\begin{equation}\label{eq.Dmintraces}
D_{\min}(A_3)=\lbrace v=(E,B) \in  D_\mathrm{max}(A_3); \; \tau_E=0, \, \tau_B=0 \rbrace.   
\end{equation}
\end{lemma}
\begin{proof}
    First of all, recall that if $(E,B) \in \cH_3$, by the Hodge decomposition we have the orthogonal decomposition
    \[
    E=E_0+\sum_{j\geq 1} E_j+E_H, \ \ 
    B=B_0+\sum_{j\geq 1} B_j+B_H,
    \]
    and so, by Theorem \ref{theo.Dmax3} we have that if $(E,B) \in D_\mathrm{max}(A_3)$ then 
    \begin{equation}\label{eq.DminDminH}
    (E,B) \in D_{\min}(A_3) \iff (E_H,B_H) \in D_{\min}(A_3).
    \end{equation}
    Furthermore, writing $E_H=\sum_{\ell=1}^m re_\ell\chi_\ell$ and $B_H=\sum_{\ell=1}^m rb_\ell\chi_\ell$, by Lemma \ref{lemma.tecH1sobolev} we have 
    \[
    (E_H,B_H) \in D_\mathrm{max}(A_3) \iff re_\ell, rb_\ell \in H^1(0,\infty), \quad \forall \ell=1,\dots,m,
    \]
    and moreover the graph norm $\|\cdot\|_{A_3}$ (recall its definition in \eqref{eq.defgraphnorm}) satisfies 
    \begin{equation}\label{eq.graphnormA3}
    \|(E_H,B_H)\|_{\cH_3}^2+ \|A_3(E_H,B_H)\|_{\cH_3}^2= \sum_{\ell=1}^m\int_0^\infty(|re_\ell|^2+|rb_\ell|^2+|(re_\ell)'|^2+|(rb_\ell)'|^2) dr. 
    \end{equation}
    After these preliminary observations we are ready to prove \eqref{eq.Dmintraces}.
    First, if $(E,B) \in D_{\min}(A_3)$, then  $(E_H,B_H) \in D_{\min}(A_3)$ and so by definition there exists a sequence $(E_{H,j},B_{H,j})_j \in D(A_3^0)$ that converges to $(E_H,B_H)$ with respect to the graph norm, and thus, if $E_{H,j}=\sum_{\ell=1}^m re_{j,\ell}\chi_{\ell}$ and $B_{H,j}=\sum_{\ell=1}^m rb_{j,\ell}\chi_{\ell}$, by \eqref{eq.graphnormA3} we have that $re_{j,\ell},rb_{j_\ell}$ are smooth compactly supported functions with zero traces and 
    \[
    re_{j,\ell} \rightarrow re_\ell, \ \  rb_{j,\ell} \rightarrow rb_\ell, \quad \text{in} \ \ H^1(0,+\infty), \quad \text{as} \ \ j \rightarrow +\infty,
    \]
    for all $\ell=1,\dots,m$. Therefore, by continuity of the trace we get that $\tau_E=0$ and $\tau_B=0$.
    
    On the other hand, suppose $(E,B) \in D_{\mathrm{max}}(A_3)$ satisfies $\tau_E=0$ and $\tau_B=0$. Then, with the previous notation, we have that for each $\ell=1,\dots,m$ (see Theorem 8.12 in \cite{B})
    \[
    re_\ell, rb_\ell \in \lbrace f \in H^1(0,+\infty); f(0)=0 \rbrace =H^1_0(0,+\infty):=\overline{C_c^\infty(0,+\infty)}^{H^1}. 
    \]
    Hence, there exists $(re_{j,\ell})_j,(rb_{j,\ell})_j \in C_c^\infty(0,+\infty)$ such that 
    \[
    re_{j,\ell} \rightarrow re_\ell, \ \  rb_{j,\ell} \rightarrow rb_\ell, \quad \text{in} \ \ H^1(0,+\infty), \quad \text{as} \ \ j \rightarrow +\infty.
    \]
    Therefore, by \eqref{eq.graphnormA3}, on defining $E_{H,j}=\sum_{\ell=1}^m re_{j,\ell}\chi_{\ell}$ and $B_{H,j}=\sum_{\ell=1}^m rb_{j,\ell}\chi_{\ell}$, we have that the sequence $(E_{H,j},B_{H,j})_j \subseteq D(A_3^0)$ converges to $(E_H,B_H)$ with respect to the graph norm. This shows that $(E_H,B_H) \in D_{\min}(A_3)$ and hence, by \eqref{eq.DminDminH}, that $(E,B) \in D_{\min}(A_3)$. This proves the second inclusion of \eqref{eq.Dmintraces} and concludes the proof. 
\end{proof}
The last ingredient we need to prove Theorem \ref{theo.charsa} is the following lemma, which provides a characterization of the deficiency subspaces $\mathscr{K}_\pm$ (cf. Theorem \ref{theoremRS2}) in our context. 
\begin{lemma}\label{lemma.Kpm}
    Let $\mathscr{K}_\pm=\mathrm{Ker}(i\mp (A_3^0)^\ast)$, and let 
    \[
    \Psi_{\pm}:\C^m \rightarrow \cH_3, \quad w \mapsto \begin{pmatrix}
        e^{-r}\iota(w) \\
        \mp e^{-r}\iota(Jw)
    \end{pmatrix}.
    \]
    Then $\Psi_{\pm}(\C^m)=\mathscr{K}_\pm$ and $\Psi_{\pm}$ are isometries into their images.
\end{lemma}
\begin{proof}
We first prove that $\Psi_{\pm}$ are isometries into their images. To this end we notice that for $w \in \C^m$,
\[
\begin{split}
\|e^{-r}\iota(w)\|^2_{L^2}&=\int_0^{+\infty}e^{-2r} \int_N |\iota(w)|^2_gr^2dr d_h \\
&=\int_0^{+\infty}e^{-2r}\int_N |\iota(w)|^2_hdr d_h\\
&= \frac{1}{2}|w|_{\C^m}^2,
\end{split}
\]
and so 
\[
\|\Psi_{\pm}w\|_{\cH_3}^2=\|e^{-r}\iota(w)\|^2_{L^2}+\|e^{-r}\iota(Jw)\|^2_{L^2}=\frac{1}{2}|w|_{\C^m}^2+\frac{1}{2}|Jw|_{\C^m}^2=|w|_{\C^m}^2.
\]
To prove that $\Psi_\pm(\mathbb C^m)=\mathscr K_\pm$, we first note that $\Psi_\pm w\in D((A_3^0)^*)$, moreover, since $\mathsf{C}=\ast_N\partial_r$ on the harmonic components, the identity
$\ast_N\iota(w)=\iota(Jw)$ yields
\[
\mathsf{C}\bigl(e^{-r}\iota(w)\bigr)
=-e^{-r}\iota(Jw),
\]
and (recall $J^2=-I$)
\[
\mathsf{C}\bigl(e^{-r}\iota(Jw)\bigr)
=-e^{-r}\iota(J^2w)
=e^{-r}\iota(w),
\]
which give 
\[
\begin{aligned}
(A_3^0)^*\Psi_\pm w
&=
\begin{pmatrix}
-i\mathsf{C}\bigl(\mp e^{-r}\iota(Jw)\bigr)\\
i\mathsf{C}\bigl(e^{-r}\iota(w)\bigr)
\end{pmatrix}\\
&=
\begin{pmatrix}
\pm i e^{-r}\iota(w)\\
-i e^{-r}\iota(Jw)
\end{pmatrix}
=\pm i\Psi_\pm w.
\end{aligned}
\]
Therefore, we have proved
$\Psi_\pm(\mathbb C^m)\subseteq\mathscr K_\pm=\mathrm{Ker}((A_3^0)^\ast \mp iI)$.

Next, let $(E,B)\in\mathscr K_\pm$ and prove the reverse inclusion. By Lemma \ref{lemma.A3} we have $E=E_H$ and $B=B_H$, and so we may write 
\[
E=r\iota(e)=\sum_{\ell=1}^mre_\ell \chi_\ell,\qquad B=r\iota(b)=\sum_{\ell=1}^mrb_\ell \chi_\ell,
\]
with $e,b\in L^2((0,\infty),r^2\,dr;\mathbb C^m)$. Therefore, the equation
\[
(A_3^0)^\ast
\begin{pmatrix}
E \\
B
\end{pmatrix}
=\pm i 
\begin{pmatrix}
    E \\
    B
\end{pmatrix}
\]
is equivalent to
\[
\begin{cases}
-iJ(rb)'=\pm i\,re,\\
iJ(re)'=\pm i\,rb,
\end{cases}
\]
which in turn is equivalent to
\[
\begin{cases}
(rb)'=\pm J(re),\\
(re)'=\mp J(rb).
\end{cases}
\]
Next, differentiating the second equation and using the first one we obtain
\[
(re)''=\mp J(rb)'
=\mp J\bigl(\pm J(re)\bigr)=re.
\]
Every solution of this equation has the form
\[
re(r)=e^{-r}w+e^r \tilde{w},
\qquad w,\tilde{w}\in\mathbb C^m,
\]
and, moreover, since by hypothesis $re\in L^2((0,\infty);\mathbb C^m)$, necessarily $\tilde{w}=0$.
Thus
\[
re(r)=e^{-r}w,
\]
and (since $rb=\pm J(re)'$),
\[
rb(r)=\mp e^{-r}Jw,
\]
for some $w \in \C^m$. Consequently,
\[
\begin{pmatrix}
    E \\
    B
\end{pmatrix}
=
\begin{pmatrix}
e^{-r}\iota(w)\\
\mp e^{-r}\iota(Jw)
\end{pmatrix}
=\Psi_\pm w.
\]
This proves the reverse inclusion and hence that
$\Psi_\pm(\mathbb C^m)=\mathscr K_\pm$.
\end{proof}

By Lemma \ref{lemma.Kpm} we have that each unitary map $U: \mathscr{K}_+ \rightarrow \mathscr{K}_-$ can be written as 
\[
U=\Psi_- S \Psi_+^{-1},
\]
where $S \in U(m)$ is a unitary map in $\C^m$. In particular, by Theorem \ref{theoremRS2} we have that the self-adjoint extensions of the symmetric closed operator $(A_{3,\min},D(A_{3,\min}))$ have the form $(A_3^S, D(A_3^S))$, where 
\[
D(A_3^S)=\lbrace v_0+ \Psi_+w+ \Psi_-Sw; \; v_0 \in D_{\min}(A_3), \, w \in \C^m \rbrace,
\]
and 
\[
A_3^S(v_0+ \Psi_+w+ \Psi_-Sw)=A_{3,\min} v_0+ i\Psi_+w-i\Psi_-Sw, \quad v_0+ \Psi_+w+ \Psi_-Sw \in D(A_3^S).
\]
We finally characterize these self-adjoint extensions of the Maxwell operator explicitly in terms of boundary conditions at the vertex of the cone, by combining this abstract characterization with Lemma \ref{lemma.A30trace}, namely we prove Theorem \ref{theo.charsa}.

\begin{proof}[Proof of Theorem \ref{theo.charsa}]
The fact that the self-adjoint extensions of $(A_{3,\min},D(A_{3,\min}))$
are in bijective correspondence with $U(m)$ was already established before 
using Theorem \ref{theoremRS2}. Hence, we prove \eqref{eq.domains}.

Let us call $D_J$ the RHS of \eqref{eq.domains} and prove again the double inclusion. Let $v=v_0+ \Psi_+w+ \Psi_-Sw \in D(A_3^S)$, with $v_0 \in D_{\min}(A_3)$ and $w \in \C^m$. We write as always $v=(E,B) \in \cH_3$. Due to the structure of $D(A_3^S)$ in this case the harmonic components of $E$ and $B$ have the form 
\[
E_H=E_{H,0}+E_S, \ \ B_H=B_{H,0}+B_S,
\]
with $(E_{H,0},B_{H,0}) \in D_{\min}(A_3)$, $E_S=e^{-r}(\iota(w)+\iota(Sw))=e^{-r}(\iota(w+Sw))$ and $B_S=e^{-r}\iota(-Jw+JSw)$. Hence, since $\tau_{E_{H,0}}=0$ and $\tau_{B_{H,0}}=0$, by Lemma \ref{lemma.A30trace}, we get
\[
\tau_E=\tau_{E_S}=\lim_{r \rightarrow 0}e^{-r}(w+Sw)=w+Sw,
\]
and  
\[
\tau_B=\tau_{B_S}=\lim_{r \rightarrow 0^+} e^{-r}(-Jw+JSw)=-Jw+JSw.
\]
In conclusion
\[
\begin{split}
\tau_E-J \tau_B&=w+Sw-J(-Jw+JSw)\\
&=w+Sw-w+S w\\
&=2Sw
\end{split}
\]
and 
\[
\tau_E+J \tau_B=2w,
\]
which proves $\tau_E-J\tau_B=S(\tau_E+J\tau_B)$ and so that $D(A_3^S)\subseteq D_J$. 

On the other hand, if $v=(E,B) \in D_J$, we may define 
\[
w=\frac{1}{2}(\tau_E+J\tau_B) \in \C^m, 
\]
which, by definition of $D_J$, yields 
\[
Sw=\frac{1}{2}(\tau_E-J\tau_B).
\]
Thus, setting $v_S=\Psi_+w+\Psi_-Sw=(E_S,B_S) \in \cH_3$ and arguing as before, we obtain
\[
\tau_{E_S}=w+Sw=\frac{1}{2}(\tau_E+J\tau_B)+\frac{1}{2}(\tau_E-J\tau_B)=\tau_E,
\]
and 
\[
\tau_{B_S}=-Jw+JSw=-J\Bigl(\frac{1}{2}(\tau_E+J\tau_B)\Bigr)+J \Bigl(\frac{1}{2}(\tau_E-J\tau_B)\Bigr)=-J^2\tau_B=\tau_B.
\]
This proves that $v_0=v-v_S=(E-E_S,B-B_S) \in D_{\mathrm{max}}(A_3)$ belongs to $D_{\min}(A_3)$, again by Lemma \ref{lemma.A30trace}, since $v_0$ has harmonic components with zero traces. 

The well-posedness result for the Cauchy problem \eqref{eq.MaxwellC} associated with the self-adjoint operator $(A_3^S,D(A_3^S))$ follows once again by using the corresponding unitary group $(U(t))_{t \in \R}$ with $U(t)=e^{itA_3^S}$, as in the proof of Theorems \ref{theo.WP2} and  \ref{theo.WP3}. This concludes the proof of the theorem. 
\end{proof}

\section{Final comments}\label{sec.fincomm}
\subsection{The singularity at the tip}\label{subsec.conetip} 
As anticipated in the introduction, let us emphasize that the singularity at the vertex of the cone is reflected in the domain of the symmetric operator $(A,D(A))$ under consideration. In the first place, what we have shown in other terms means that if
\[
D_{\max}(A)=D_{\min}(A),
\]
then the operator is essentially self-adjoint, and no additional boundary conditions at the vertex are required to obtain a well-posed evolution problem. This is the case for the Maxwell operator $A_2$ (see \eqref{eq.defA2maintheo}) on our two-dimensional cones, as well as for the Maxwell operator $A_3$ (see \eqref{eq.defA3maintheo}) on the three-dimensional cone $\mathrm{C}(N)$ when the space of harmonic $1$-forms $\mathscr{H}^1(N;\C)$ is trivial.

On the other hand, when $\mathrm{dim}_\C\mathscr{H}^1(N;\C)=m>0$, Theorem \ref{theo.nonsa} shows that the minimal and maximal domains of $A_3$ do not coincide, so that $A_{3,\min}$ is not self-adjoint. In this setting, we characterized its self-adjoint extensions first in abstract terms, using Theorem \ref{theoremRS2}, and then through explicit boundary conditions at the cone tip, as stated in Theorem \ref{theo.charsa}. In particular we proved that for any unitary map $S$ on $\C^m$, we have a self-adjoint extension $(A_3^S,D_3^S)$, 
where
\[
D_3^S=\lbrace v=(E,B) \in D_3; \; \tau_E-J \tau_B=S (\tau_E+J\tau_B) \rbrace,
\]
with $\tau_E$ and $\tau_B$ the traces of the harmonic components of the electric vector field and the magnetic vector fields and $J$ represents the
Hodge star $\ast_N$ in the chosen orthonormal basis of harmonic
$1$-forms; in particular, $J^2=-I$ and $J^\ast=-J$.
Writing the harmonic components as (recall $\chi_1,\dots,\chi_m$ is an orthonormal basis of the harmonic forms)
\[
E_H(t,r,y)=\sum_{\ell=1}^m re_\ell(t,r)\chi_\ell(y),
\qquad
B_H(t,r,y)=\sum_{\ell=1}^mrb_\ell(t,r)\chi_\ell(y),
\]
the traces are
\[
\tau_E(t)=\lim_{r\rightarrow 0^+}re(t,r),
\qquad
\tau_B(t)=\lim_{r\rightarrow 0^+}rb(t,r).
\]
The boundary condition admits a direct interpretation in terms of
incoming and outgoing harmonic modes. With our convention
$\partial_tu-iA_3^Su=0$, the evolution equations are
\[
\partial_tE=\mathcal CB,
\qquad
\partial_tB=-\mathcal CE,
\]
and so the harmonic coefficients satisfy
\[
\partial_t(re)=J\partial_r(rb),
\qquad
\partial_t(rb)=-J\partial_r(re).
\]
Consequently, setting
\[
p=re+Jrb,
\qquad
q=re-Jrb,
\]
and using $J^2=-I$, we obtain
\[
\partial_tp-\partial_rp=0,
\qquad
\partial_tq+\partial_rq=0.
\]
Thus $p$ is transported towards the tip, along characteristics
$r+t=\mathrm{constant}$, whereas $q$ is transported away from
the tip, along characteristics $r-t=\mathrm{constant}$. We therefore refer to them as the incoming and
outgoing harmonic amplitudes, relative to the cone tip.

In these variables, the boundary condition takes the form
\[
q(t,0)=Sp(t,0).
\]
It specifies how an incoming harmonic profile is transformed into
an outgoing one upon reaching the vertex. More explicitly, if
$p_0=p(0,\cdot)$ and $q_0=q(0,\cdot)$, then, for $t\geq0$,
\[
p(t,r)=p_0(r+t),
\qquad
q(t,r)=
\begin{cases}
q_0(r-t),&r>t,\\
Sp_0(t-r),&0<r<t.
\end{cases}
\]
For initial data in $D_3^S$, the compatibility condition
$q_0(0)=Sp_0(0)$ makes the two expressions agree along $r=t$, while the unitarity of $S$ expresses conservation of energy at the tip, i.e. 
\[
\frac{d}{dt}\bigl(\|E_H(t)\|_{L^2}^2+\|B_H(t)\|_{L^2}^2\bigr)
=\frac{d}{dt}\frac12\int_0^\infty \bigl(|p(t,r)|^2+|q(t,r)|^2\bigr)\,dr
=\frac12\bigl(|q(t,0)|^2-|p(t,0)|^2\bigr)=0.
\]

Two particular choices have familiar boundary-condition analogues.
If $S=-I$, the condition reduces to $\tau_E=0$; if $S=I$, it
reduces to $\tau_B=0$. These are the harmonic-sector analogues
of perfect electric and perfect magnetic conductor conditions,
respectively. Since the cone tip is not a regular material
boundary, these analogies do not assert that a specific physical
material realizes the corresponding extension. Such an
identification would require an additional model of the tip or
a limiting procedure.
\subsection{On the self-adjoint extensions for the Laplacian}
We emphasize that the essential self-adjointness of the Maxwell operators $A_2^0$ and $A_3^0$ when $m=\mathrm{dim}_\C(\mathscr{H}^1(N;\C))=0$ does not imply the essential self-adjointness of the Laplace-Beltrami operator initially defined on compactly supported smooth forms on the corresponding metric cone. Thus, our results do not contradict the failure of essential self-adjointness that can occur for Laplace-Beltrami operators in the presence of conical singularities or punctures (cf. \cite{CdV}).

Let us consider, for instance, the three-dimensional case, in the case of $m=0$. For sufficiently regular solutions, \eqref{eq.MaxwellCmaintheo} implies the wave equation
\[
\partial_t^2F+\mathsf{C}^2F=0,
\]
where, denoting by $d^\ast$ the formal adjoint of $d$ and by $\Delta=dd^\ast+d^\ast d$ the Laplace-Beltrami operator,
\begin{equation}\label{eq.CDelta}
\mathsf{C}^2F=d^\ast dF=\Delta F, \quad \text{if } d^\ast F=0.
\end{equation}
Then, consider the operator
\[
(A_3^0)^2:D_3^0\subseteq\cH_3\longrightarrow\cH_3,
\]
defined on $D_3^0$ (recall its definition in \eqref{eq.defD30}) as 
\[
(A_3^0)^2=
\begin{pmatrix}
\mathsf{C}^2 & 0 \\
0 & \mathsf{C}^2
\end{pmatrix},
\]
so that in particular, by \eqref{eq.CDelta},
\[
(A_3^0)^2=
\begin{pmatrix}
\mathsf{C}^2 & 0 \\
0 & \mathsf{C}^2
\end{pmatrix}
=
\begin{pmatrix}
\Delta & 0 \\
0 & \Delta
\end{pmatrix}
\]
on pairs of co-closed $1$-forms. Since $A_{3}$ (defined on its maximal domain) is self-adjoint, its square $A_3^2$ is self-adjoint and nonnegative, with domain $D(A_3^2)=\{u\in D(A_3); \; A_3u\in D(A_3)\}$. Moreover,
\[
(A_3^0)^2\subseteq A_3^2.
\]
Thus, $(A_3^0)^2$ admits a self-adjoint extension, but this does not imply that it is essentially self-adjoint, since, in general,
\[
\overline{(A_3^0)^2}\neq\bigl(\overline{A_3^0}\bigr)^2.
\]
The distinction between closing a second-order operator and composing closed first-order operators also appears in the construction of the scalar Laplace-Beltrami operator by Cheeger and Taylor in \cite{CT}. In their notation, the generalized Neumann realization is $\Delta_N=\overline{d^\ast_c}\,\overline d=(\overline d)^*\overline d$, where $d^\ast_c$ denotes the restriction of $d^\ast$ to compactly supported smooth forms. The generalized Dirichlet realization is $\Delta_D=\overline{d^\ast}\,\overline{d_c}=(\overline{d_c})^*\overline{d_c}$. In the conic setting without boundary considered there, these realizations agree on functions and define the self-adjoint operator denoted by $\overline\Delta$. This operator need not coincide with the closure of the Laplace-Beltrami operator initially defined on smooth and compactly supported functions.

\sectionnotoc{Acknowledgments}
I would like to thank Jared Wunsch for introducing me to these problems during a research visit to Northwestern University in the fall of 2024, and for his support and many helpful discussions throughout the preparation of this work.

\sectionnotoc{AI declaration}
I began working on this problem in the fall of 2024, proving the results in the two-dimensional case and starting to study the three-dimensional case before AI tools became widely available. In the final stages of this work, I used ChatGPT 6 Astra to simplify certain arguments, to assist in deriving certain results in the three-dimensional case, to gain a deeper understanding of their physical interpretation as discussed in Section \ref{sec.fincomm}, and finally to revise the proofs and parts of the exposition. Nevertheless, I wrote the manuscript myself and take full responsibility for its content.

\vspace{10mm}

\appendix
\section{Useful results}\label{sec.app}
The goal of this section is to provide some
useful results that we use throughout the paper.
We begin with the following criterion for the essential 
self-adjointness (see \cite{RS}, p. 257).
\begin{theorem}\label{theoremRS}
Let $T:D(T)\subseteq \cH\rightarrow \cH$ be a densely defined symmetric operator
on a Hilbert space $H$. Then the following assertions are equivalent:\\
$(i)$ $T$ is essentially self-adjoint;\\
$(ii)$ $\mathrm{Ker}(T^\ast \pm iI)= \lbrace 0 \rbrace$;\\
$(iii)$ $\mathrm{Ran}(T \pm iI)$ are dense.
\end{theorem}

To characterize the self-adjoint extension of a symmetric closed operator we also need the next result (see Theorem X.2 and its corollary in \cite{RS2}).

\begin{theorem}\label{theoremRS2}
    Let $T:D(T)\subseteq \cH \rightarrow \cH$ be a densely defined symmetric closed operator. Then the self-adjoint extensions of $(T,D(T))$ are in one-to-one correspondence with unitary maps 
    \[
    U:\mathscr{K}_+\rightarrow \mathscr{K}_-,
    \]
    where $\mathscr{K}_{\pm}=\mathrm{Ker}(i\mp T^\ast)$. Moreover, if $U:\mathscr{K}_+\rightarrow \mathscr{K}_- $ is a unitary map of this type, then the corresponding self-adjoint extension $(T_U,D(T_U))$ is defined by 
    \[
    D(T_U)=\lbrace v+v_++Uv_+; \; v \in D(T), \, v_+ \in \mathscr{K}_+ \rbrace,
    \]
    and
    \[
    T_U (v+v_++Uv_+)=Tv+iv_+-iUv_+, \quad v+v_++Uv_+ \in D(T_U).
    \]
\end{theorem}

We next recall the Hodge decomposition theorem (see, e.g., Theorem 5.2 in \cite{We}). 
\begin{theorem}\label{theo.Hodge}
Let $(M,g)$ be a closed oriented Riemannian manifold, with $\mathrm{dim}\,M=n$ and $\partial M=\emptyset$.
Then, for any $k \in \lbrace 1,\dots, n \rbrace$ one has
\[
\Omega^k(M;\C)= d\Omega^{k-1}(M;\C)\oplus \mathscr{H}^k(M;\C) \oplus d^\ast \Omega^{k+1}(M;\C),
\] 
where $d^\ast$ denotes the (formal) adjoint of $d$ and $\mathscr{H}^k(M;\C)$ the space of harmonic $k$-forms 
\end{theorem}

\end{document}